\documentclass{article}
\usepackage{graphicx} % Required for inserting images
\usepackage{amsmath, amsthm, amssymb, amsfonts, color}
\usepackage{hyperref}
\usepackage[a4paper,asymmetric]{geometry}
\usepackage{hyperref}
\usepackage{float}
\usepackage{tabularx} 
\usepackage{graphicx} 
\usepackage{mathtools} 
\usepackage{mathtools}
\usepackage{cleveref}
\usepackage{enumerate}
\usepackage{verbatim}
\usepackage{tikz,tikz-cd,tikz-3dplot}
\usetikzlibrary{graphs,graphs.standard}
\usepackage{amssymb}
\usetikzlibrary{matrix}
\usetikzlibrary{arrows}
\usepackage[noend]{algpseudocode}
\usepackage[format=plain, font=footnotesize]{caption}
\usepackage[normalem]{ulem}
\usepackage{subcaption}
\usepackage{comment}
\usepackage{mathrsfs}
\usepackage{enumitem}
\usepackage{dsfont}
\usepackage{tikz-cd} 
\usepackage{changepage}
\usepackage[sort]{cite}
\usepackage{blindtext}

\newcommand{\Gr}{\mathrm{Gr}}
\newcommand{\PP}{\mathbb{P}}

\newcommand{\CC}{\mathbb{C}}

\usepackage{listings}
\definecolor{codedarkgreen}{RGB}{51, 133, 4}
\definecolor{codemaroon}{RGB}{133, 5, 63}
\definecolor{codeteal}{RGB}{0, 128, 96}
\lstdefinelanguage{Macaulay2}{
        classoffset=1,
        keywords={radical, minors, matrix, gens, Ideal, map, kernel, needsPackage, i1, i2, i3, i4},
        keywordstyle={\color{blue}},
        classoffset=2,
        morekeywords={from, to, list},
        keywordstyle={\color{codemaroon}},
        classoffset=3,
        morekeywords={QQ},
        keywordstyle={\color{codedarkgreen}},
        classoffset=4,
        morekeywords={MonomialOrder, List},
        keywordstyle={\color{codeteal}}
}
\lstdefinelanguage{Julia}{
frame=single,	 
numbers=right,
classoffset=1,
keywords={using, mixed_volume},
keywordstyle={\color{blue}}
}
\usepackage{cleveref}
\usepackage[english]{babel}
\usepackage[utf8]{inputenc}
\usepackage[colorinlistoftodos]{todonotes}    
\usepackage{setspace}
\usepackage{inconsolata} % very nice fixed-width font included with texlive-full
\usepackage{float}
\usepackage{hyperref}
\hypersetup{
     colorlinks = true,
     linkcolor = blue,
     anchorcolor = blue,
     citecolor = red,
     filecolor = blue,
     urlcolor = blue
     }
\usepackage{url}
\usepackage{cancel}
\usepackage{enumitem}
\usepackage{underscore}
\setlist[enumerate]{itemsep=1mm}
\usepackage{tikz, tikz-cd}
\usepackage{verbatim}
\usepackage[ruled,inoutnumbered]{algorithm2e}
\usepackage[sort]{cite}

\theoremstyle{plain}
\newtheorem{theorem}{Theorem}[section] 
\newtheorem{proposition}[theorem]{Proposition}
\newtheorem{lemma}[theorem]{Lemma}
\newtheorem{conjecture}[theorem]{Conjecture}
\newtheorem{corollary}[theorem]{Corollary}

\theoremstyle{definition}
\newtheorem{definition}[theorem]{Definition}

\theoremstyle{remark}
\newtheorem*{remark}{Remark}

\crefname{conjecture}{Conjecture}{Conjectures}

\title{Algebra and Geometry of Resectioning Problems for Lines}
\author{
\large Erin Connelly\textsuperscript{1}, Elima Shehu\textsuperscript{2}\\[0.5em]
\small
\textsuperscript{1}Department of Mathematics, University of Osnabr\"uck, Germany\\
\small
\textsuperscript{2}Otto von Guericke University Magdeburg, Germany
}
\date{\today}

\begin{document}
\setlength{\fboxsep}{0pt}
\maketitle
\begin{abstract}
In this paper, we study camera resectioning from line correspondences using tools from algebraic geometry. For a fixed configuration of lines in \(\PP^3\), we consider the Zariski closure of all tuples of image lines arising from full-rank pinhole cameras with centers
off every world line. Under explicit general-position hypotheses, we describe this resectioning variety by a saturated determinantal ideal. The saturation removes components coming from degenerate cameras; after this removal, we prove set-theoretic equality, radicality, and hence equality with the vanishing ideal. We also investigate the Euclidean distance degree of line resectioning varieties numerically and conjecture a quartic formula in the number of world lines.
\end{abstract}

\section{Introduction}\label{sec:intro}
The classical pinhole camera model is represented by a full-rank $3\times 4$ projective matrix $C$ mapping world points $q\in\PP^3$ to image points $p\in\PP^2$ \cite{HZ04}:
$$ C:\PP^3\dashrightarrow\PP^2\quad\quad q\mapsto Cq.$$
The \textit{center} of a camera $C$ is the unique point $O$ at which $C$ is undefined. The pinhole camera continues to serve as a good model of physical cameras and is still in use today in modern computer vision applications, such as Structure from Motion (SfM) \cite{SfM} and Simultaneous Localization and Mapping (SLaM) \cite{SLaM}. Two questions arise once world lines and their images are given. The computational
question asks whether the camera can be recovered from the correspondences. The algebraic question asks for a description, by polynomial equations, of all configurations of image lines that are compatible with some camera. In this paper, we address both questions for a single
camera and a fixed configuration of $n$ world lines
in general position.

Recently, there has been a push to study the intersection of computer vision and algebraic geometry, which has been given the name algebraic vision \cite{JoswigAlgVision}\cite{AlgVisionSnapshot}. The three basic problems of interest in this field are \textit{3D image reconstruction}, which studies the problem of reconstructing cameras $C_i$ and world points $q_j$ from known image points $p_{ij}$, \textit{triangulation} (also known as \textit{the multiview problem}), which studies the reconstruction of world points when both the cameras and image points are known, and the \textit{resectioning} problem (also known as \textit{camera pose estimation}), which studies the reconstruction of cameras when both the world points and image points are known \cite{HZ04}. In applications, triangulation is generally used when the cameras are in a fixed rig, such as when they are mounted on a vehicle and the relative pose is known at all times with a high degree of accuracy. This requires the initial pose of the cameras to be estimated via resectioning before being put into use \cite{GarciaMCS}. In applications where the relative pose of the cameras is unknown, such as when reconstructing a 3D model of a building from tourist photos \cite{AgarwalRome}, the 3D image reconstruction algorithm must be used instead. Historically, the majority of research in the field has focused on the first two problems, but resectioning has seen more study recently from works such as \cite{Connelly23}, \cite{Rydell2023}. 

\paragraph{1.1 Duality} In \cite{agarwal2019ideals}, Agarwal et al. laid out a symmetric diagram illustrating the relationships between all of the varieties in play within the three major problems in algebraic vision, linked by projection and specialization. They also proved a number of results for the triangulation problem, such as finding Gr\"obner bases for the vanishing ideals of the relevant varieties. In \cite{Connelly23}, the authors exchanged the roles of cameras and world points algebraically in order to prove a number of equivalent results for the resectioning problem. In doing so, they drew on a notion of duality between these two problems.

This duality was first considered in \cite{OriginalCWPaper} in the form of Carlsson-Weinshall Duality, which observed that, up to choice of coordinates on the resulting images, pinhole cameras had only~\(3\) degrees of freedom. It followed that after a suitable change of coordinates, cameras could be represented by \(C=\phi(\hat{O})\) where \(\hat{O}\in\PP^3\), and it was observed that \(\phi(\hat{O})q\sim\phi(q)\hat{O}\). This allowed for the exchange of cameras and world points, but only in the setting where the choice of coordinates in each image plane was ignored.

This requirement made CW-duality unsuitable for showing a duality between the triangulation and resectioning problems. Instead, the authors in \cite{Connelly23} constructed $3\times 12$ 'hypercameras'~$Q_i$ out of the world points $q_i$ and showed that \(Cq_i\sim Q_i\text{vec}(C)\), where \(\text{vec}(C)\) is the vectorization of $C$ and $\sim$ is used to indicate projective equality. This duality was used to adapt some of the major triangulation results of \cite{agarwal2019ideals} to the setting of resectioning. Further, the proofs in \cite{Connelly23} were able to follow the same general structure as the equivalent proofs in \cite{agarwal2019ideals}, with some additional complexity owing to the non-general structure of the hypercameras.

Our paper follows up on this study of duality by adapting the triangulation results of \cite{breiding2023line} to the realm of resectioning. In contrast to previous research, \cite{breiding2023line} studies the problem of triangulation from image lines rather than image points. This was motivated by real world applications which rely on common lines between images rather than points, due to the frequency of visually distinct lines in many objects of interest \cite{FabriPoseLines}. 
This introduces additional complexity to creating 'dual' theorems for resectioning, since there is no known method for creating world lines from cameras, or vice versa, while preserving the algebraic relationships. Lines in $\PP^3$ can be represented by Pl\"ucker vectors in $\PP^5$, but the image of this transformation is only a $4$-dimensional subvariety of~$\PP^5$. Further, the Pl\"ucker
relation is quadratic, and a camera acts on Pl\"ucker coordinates through the $3\times 6$ matrix of $2\times 2$ minors of $C$, which is quadratic rather than linear in the camera. There is therefore no nice way to capture the linear relationship $CL_i\sim\ell_i$ using these coordinates.
This is expected, however, because this duality is much stronger for points than it is for lines. In particular, the basic CW duality for points and cameras does not exist in this new setting. This can be observed from the fact that a line in $\PP^3$ has $4$ degrees of freedom, but a camera has either $11$ or $3$ degrees of freedom, depending on whether or not we consider cameras equivalent up to choice of coordinates on the image. In either setting, the degrees of freedom are not equal. Despite these obstacles, it was still possible to prove a dual result to the main theorem of \cite{breiding2023line} for the setting of line resectioning, utilizing a similar proof philosophy as in \cite{Connelly23}. We believe that this body of results suggests a significant duality relationship between triangulation and resectioning, and that this duality can be applied to a larger body of results than has already been studied.

\paragraph{1.2 Summary of Results} Our starting point is the determinantal description of line multiview ideals from \cite{breiding2023line}.
Write \(L_i=\operatorname{span}\{X_i,Y_i\}\), where \(X_i,Y_i\in \PP^3\) are distinct, and represent the image line \(\ell_i\) by its normal vector in $\PP^2$ as is standard. The incidence equations are
\begin{equation}\label{eq:resectioningEquation}
\ell_i^\top C X_i=\ell_i^\top C Y_i=0, \qquad i=1,\ldots,n.
\end{equation}
These equations are linear in the twelve entries of \(C\). Stacking them gives
\[
M(\boldsymbol\ell)\operatorname{vec}(C)=0,
\]
where \(M(\boldsymbol\ell)\) is a \(2n\times12\) matrix and \(\operatorname{vec}(C)\) lists the entries of \(C\) row by row. 
Since a camera is represented by a nonzero matrix, the maximal minors of \(M(\boldsymbol\ell)\) vanish on every image tuple arising from a full-rank camera whose center avoids all world lines. Allowing independent nonzero scalings of the image-line representatives and taking the Zariski closure, these minors therefore vanish on the affine cone over the line resectioning
variety.
\par
The zero set $V(J)$, however, may contain additional components arising from degenerate cameras. This is a serious issue because the component of low-rank cameras satisfying~\Cref{eq:resectioningEquation} can be of higher dimension than the resectioning variety itself. This is in contrast to line triangulation, where the cameras are fixed and assumed to have full rank. In this case, degeneracy only occurs when the world lines pass through the camera centers. However, this degeneracy is much lower-dimensional than the variety of interest and can be accounted for with a smoothing argument \cite{breiding2023line}. We therefore must work with a saturated ideal
\[
I=J:K^\infty,
\]
where \(K\) cuts out the locus where some three image lines are concurrent, i.e have a common intersection point.

The main result is that, for a line configuration in general position and \(n\geq 6\), the ideal
\(I\) is the vanishing ideal of the line resectioning variety. We give the explicit requirements for general position in \Cref{def:generalPosition}. 
The proof has three parts. First,
we show set-theoretically that \(V(I)\) is the affine cone over the resectioning variety. Second, we prove that \(I\) is radical. 
Finally, we pass from the affine cone to the multiprojective variety using the dense locus where no image-line coordinate is zero.
In practice, image measurements are noisy, so the
observed line configuration need not be compatible
with any camera. Optimal line resectioning can
therefore be viewed as finding the closest point
on the line resectioning variety to the observations.
After choosing affine image coordinates and a
Euclidean metric, the algebraic complexity of this
problem is measured by the Euclidean distance degree:
the number of complex critical points of the squared
distance from generic data to the smooth locus of
the resulting affine variety
\cite{Draisma2016EDDegree}.

We study the Euclidean distance degree of the line
resectioning variety in a normalized affine
image-line chart.
Numerical investigations of Euclidean distance degrees also appear in the study of point
resectioning \cite{Connelly23}. Based on numerical computations using monodromy, we conjecture a quartic formula for the Euclidean
distance degree in the number of world lines (\Cref{conj:edd}).

\textbf{Acknowledgements} Erin Connelly was funded by the Deutsche Forschungsgemeinschaft
(DFG, German Research Foundation) Walter Benjamin Programme Projektnummer CO 3572/2. Elima Shehu was funded by the Deutsche Forschungsgemeinschaft (DFG, German
Research Foundation) within GRK 2297 “MathCoRe”– 314838170. 

\section{Preliminaries}\label{sec:setup}

We first recall the line image-formation map. Let
\[
\mathcal C=(C_1,\ldots,C_m)\in \PP(\operatorname{Hom}_{\CC}(\CC^4,\CC^3))^m\cong(\PP^{11})^m
\]
be an arrangement of \(m\) cameras, and let
\[
\mathbf L=(L_1,\ldots,L_n)\in\Gr(1,\PP^3)^n
\]
be an arrangement of \(n\) world lines. If \(L_i=\operatorname{span}\{X_i,Y_i\}\), then the image line under \(C_j\) is represented by the normal vector \(\ell_{ij}\) satisfying 
\[
\ell_{ij}^\top C_jX_i=0=\ell_{ij}^\top C_jY_i
\]
provided the center of \(C_j\) does not lie on~\(L_i\). If \(C_j\) has rank three and its center does not lie on~\(L_i\),
these equations are equivalent up to scale to
\[
\ell_{ij}=(C_jX_i)\times(C_jY_i).
\] Thus the line image-formation map is the rational map
\[
\Upsilon_{\mathcal C}:\Gr(1,\PP^3)^n\dashrightarrow(\PP^2)^{mn}, \qquad (L_1,\ldots,L_n)\longmapsto (C_jL_i)_{i,j}.
\]
Allowing the cameras to vary as well, the closure of the graph of the image-formation map is the universal incidence correspondence
\begin{equation} 
\Gamma^{m,n}_{\mathcal C,\mathbf L,\boldsymbol\ell} := \overline{\{(\mathcal C,\mathbf L,\boldsymbol\ell)\mid C_jL_i=\ell_{ij} \text{ for all }i\in[n],\ j\in[m]\}}\subseteq(\PP^{11})^m\times\Gr(1,\PP^3)^n\times(\PP^2)^{mn}.
\end{equation}
Here the graph is taken over full-rank cameras whose centers avoid the world lines. We say that such a camera is \textbf{admissible}.
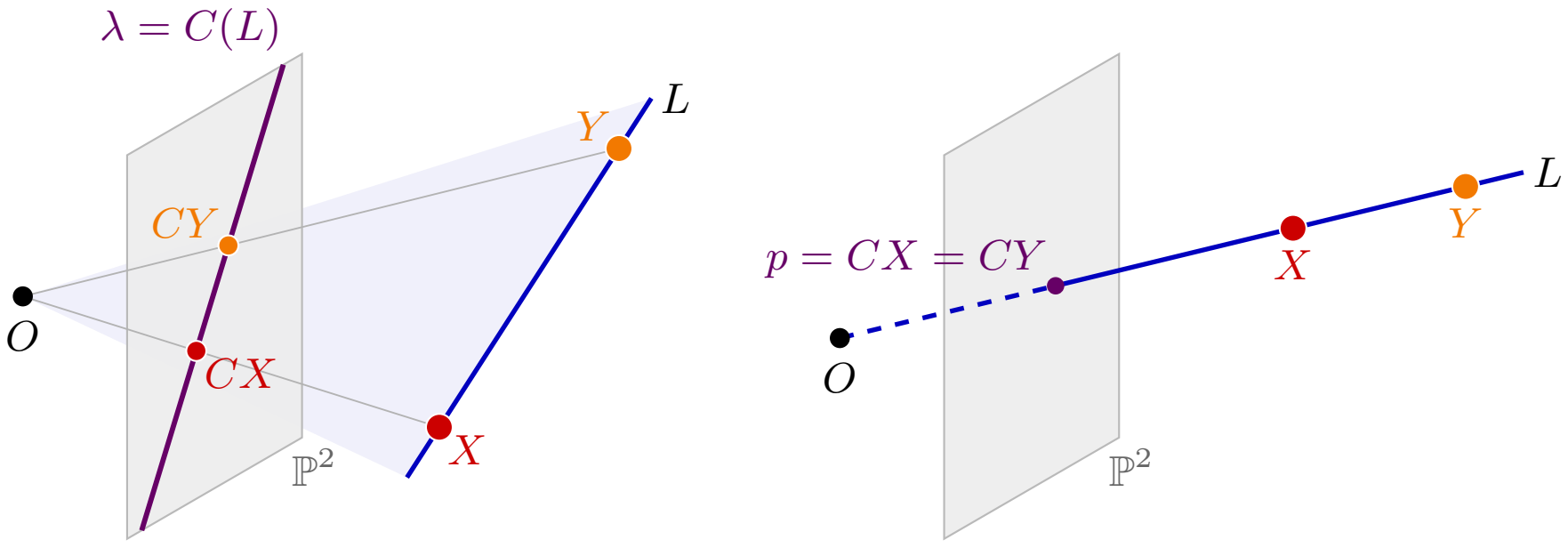
\begin{figure}[ht]\centering
\begin{tikzpicture}[scale=0.62,
  wline/.style={blue!75!black, line width=1pt},
  iline/.style={violet!80!black, line width=1.1pt},
  ray/.style={gray!60, line width=0.35pt},
  plane/.style={fill=gray!14, draw=gray!55, line width=0.4pt, fill opacity=0.9},
  view/.style={fill=blue!75!black, fill opacity=0.06, draw=none},
  cen/.style={circle, fill=black, inner sep=1.5pt},
  xcol/.style={red!80!black},
  ycol/.style={orange!95!black},
  xpt/.style={circle, fill=red!80!black, draw=white, line width=0.4pt, inner sep=2pt},
  ypt/.style={circle, fill=orange!95!black, draw=white, line width=0.4pt, inner sep=2pt},
  ipt/.style={circle, fill=violet!80!black, inner sep=1.3pt},
  lbl/.style={font=\small, inner sep=1.5pt}]

% ---------- (a): O not on L ----------
\begin{scope}

\fill[view] (0,0) -- (4.608,-2.171) -- (7.539,2.375) -- cycle;

\filldraw[plane] 
  (1.251,-2.907) -- (3.349,-1.693) --
  (3.349,2.907) -- (1.251,1.693) -- cycle;

\node[lbl, gray!80!black] at (3.50,-2.05) {$\PP^2$};

\draw[iline] (1.426,-2.806) -- (3.125,2.778);

\node[lbl, violet!80!black, anchor=south east] 
  at (3.20,2.85) {$\lambda=C(L)$};

\draw[ray] (0,0) -- (4.996,-1.569);
\draw[ray] (0,0) -- (7.151,1.773);

\draw[wline] (4.608,-2.171) -- (7.539,2.375) 
  node[lbl, black, right] {$L$};

\node[xpt] at (4.996,-1.569) {};
\node[lbl, xcol, below right] at (4.996,-1.569) {$X$};

\node[ypt] at (7.151,1.773) {};
\node[lbl, ycol, above left] at (7.151,1.773) {$Y$};

\node[xpt, inner sep=1.5pt] at (2.081,-0.654) {};
\node[lbl, xcol, below right] at (2.081,-0.654) {$CX$};

\node[ypt, inner sep=1.5pt] at (2.466,0.611) {};
\node[lbl, ycol, above left] at (2.466,0.611) {$CY$};

\node[cen] at (0,0) {};
\node[lbl, below] at (0,-0.2) {$O$};

\node[lbl, text width=5.6cm, align=center] at (3.6,-3.7)
  {(a) $O\notin L$: the plane through $O$ and $L$ 
  meets $\PP^2$ in the line $\lambda$};

\end{scope}

% ---------- (b): O on L ----------
\begin{scope}[xshift=9.8cm]

\filldraw[plane] 
  (1.251,-2.907) -- (3.349,-1.693) --
  (3.349,2.907) -- (1.251,1.693) -- cycle;

\node[lbl, gray!80!black] at (3.50,-2.05) {$\PP^2$};

% Shift the line and all its points downward
\begin{scope}[yshift=-0.5cm]

\draw[wline, dashed] (0,0) -- (2.588,0.627);

\draw[wline] (2.588,0.627) -- (8.2,1.987)
  node[lbl, black, right] {$L$};

\node[xpt] at (5.436,1.317) {};
\node[lbl, xcol, below] at (5.436,1.15) {$X$};

\node[ypt] at (7.506,1.818) {};
\node[lbl, ycol, below] at (7.506,1.65) {$Y$};

\node[ipt] at (2.588,0.627) {};
\node[lbl, violet!80!black, above left] 
  at (2.588,0.627) {$p=CX=CY$};

\node[cen] at (0,0) {};
\node[lbl, below] at (0,-0.2) {$O$};

\end{scope}

\node[lbl, text width=5.6cm, align=center] at (3.6,-3.7)
  {(b) $O\in L$: all of $L$ projects to the point $p$, 
  so $\ell=(CX)\times(CY)=0$};

\end{scope}

\end{tikzpicture}
\caption{A camera $C$ with center $O$ and a world line $L=\PP(\operatorname{span}\{X,Y\})$.
(a) If $O\notin L$ the points $CX$ and~$CY$ are distinct and span the image line
$\lambda=C(L)$. (b) If $O\in L$ every point of $L$ projects to the same point $p$, so
$\ell=(CX)\times(CY)=0$ and the image line is undefined. \textbf{Admissible} cameras are those for
which (b) never happens.
}\label{fig:collapse}
\end{figure}

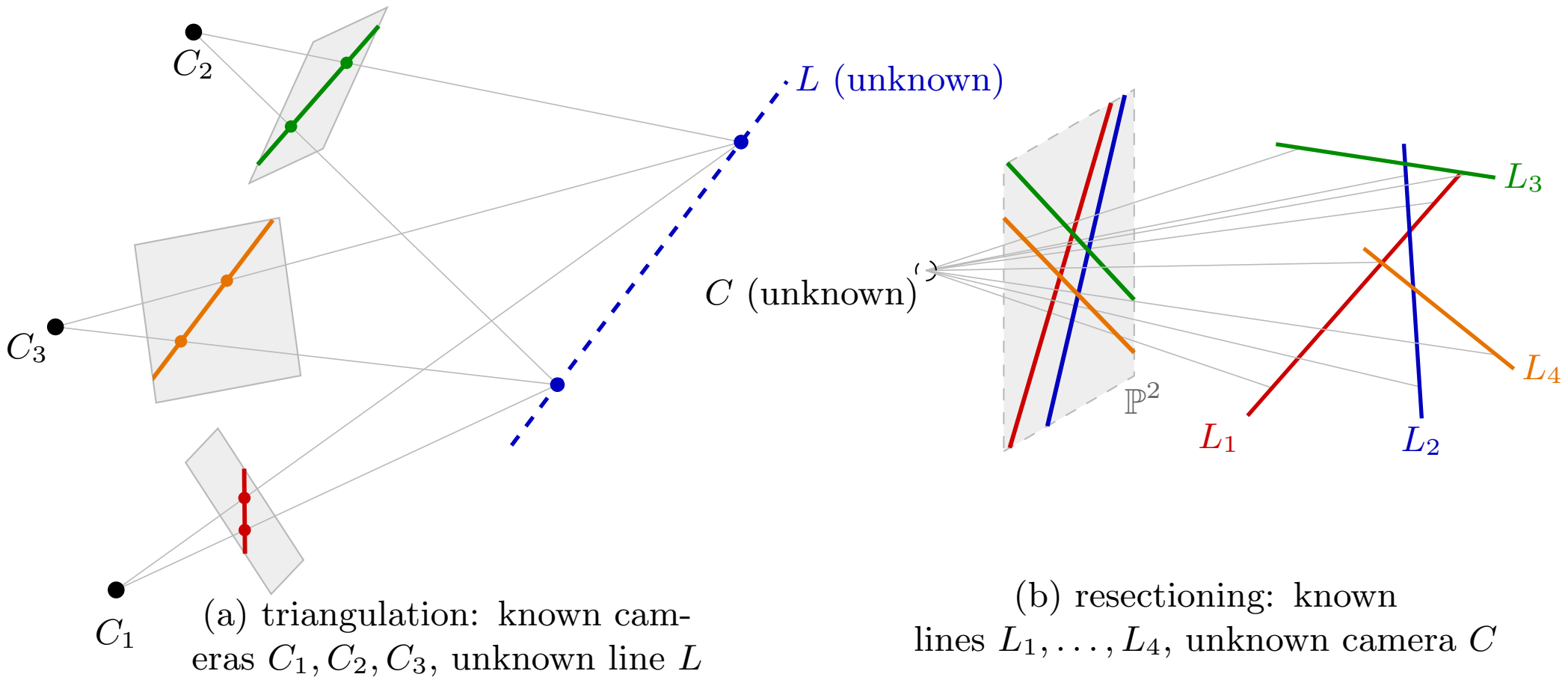
\begin{figure}[ht]
\centering
\begin{tikzpicture}[
  scale=0.55,
  wline/.style={blue!75!black, line width=1pt},
  iline/.style={line width=1.1pt},
  ray/.style={gray!55, line width=0.3pt},
  plane/.style={
    fill=gray!14, draw=gray!55,
    line width=0.4pt, fill opacity=0.9
  },
  cen/.style={circle, fill=black, inner sep=1.5pt},
  cenu/.style={
    circle, draw=black, dashed, inner sep=1.8pt
  },
  xpt/.style={
    circle, fill=blue!75!black, inner sep=1.3pt
  },
  ypt/.style={
    circle, fill=blue!75!black, inner sep=1.3pt
  },
  ipt/.style={circle, inner sep=1.1pt},
  lbl/.style={font=\small, inner sep=1.5pt}
]

% ---------- (a) triangulation: known cameras, unknown line ----------
\begin{scope}

% Original diagonal world line
\draw[wline, dashed]
  (5.835,-2.811) -- (10.265,3.041)
  node[right, lbl] {$L$ (unknown)};

% Camera C1: unchanged
\filldraw[plane]
  (2.489,-4.653) -- (1.969,-5.201) --
  (0.593,-3.086) -- (1.113,-2.537) -- cycle;

\draw[ray] (-0.524,-5.134) -- (6.573,-1.835);
\draw[ray] (-0.524,-5.134) -- (9.527,2.065);

\draw[iline, red!80!black]
  (1.548,-4.553) -- (1.535,-3.185);

\node[ipt, fill=red!80!black] at (1.544,-4.172) {};
\node[ipt, fill=red!80!black] at (1.539,-3.656) {};

\node[cen] at (-0.524,-5.134) {};
\node[lbl, below] at (-0.524,-5.5) {$C_1$};

% Camera C2: unchanged
\filldraw[plane]
  (2.803,1.958) -- (1.617,1.403) --
  (2.647,3.674) -- (3.834,4.228) -- cycle;

\draw[ray] (0.722,3.832) -- (6.573,-1.835);
\draw[ray] (0.722,3.832) -- (9.527,2.065);

\draw[iline, green!55!black]
  (1.752,1.702) -- (3.699,3.930);

\node[ipt, fill=green!55!black] at (2.288,2.315) {};
\node[ipt, fill=green!55!black] at (3.182,3.338) {};

\node[cen] at (0.722,3.832) {};
\node[lbl, below] at (0.722,3.65) {$C_2$};

% Camera C3: plane moved substantially left, without rotation
\filldraw[plane]
  (2.444,-1.689) -- (0.119,-2.125) --
  (-0.225,0.411) -- (2.100,0.847) -- cycle;

\coordinate (Othree) at (-1.500,-0.906);

% Rays to the unchanged world-line points
\draw[ray] (Othree) -- (6.573,-1.835);
\draw[ray] (Othree) -- (9.527,2.065);

% Image points on the corresponding projection rays
\coordinate (CthreeImageP) at (0.51825,-1.13825);
\coordinate (CthreeImageQ) at (1.25675,-0.16325);

% Orange image line clipped to the relocated plane
\begin{scope}
\clip
  (2.444,-1.689) -- (0.119,-2.125) --
  (-0.225,0.411) -- (2.100,0.847) -- cycle;

\draw[iline, orange!90!black]
  (barycentric cs:CthreeImageP=2,CthreeImageQ=-1) --
  (barycentric cs:CthreeImageP=-1,CthreeImageQ=2);

\node[ipt, fill=orange!90!black] at (CthreeImageP) {};
\node[ipt, fill=orange!90!black] at (CthreeImageQ) {};
\end{scope}

\node[cen] at (Othree) {};
\node[lbl, below left] at (Othree) {$C_3$};

% Original points on the unknown world line
\node[xpt] at (6.573,-1.835) {};
\node[ypt] at (9.527,2.065) {};

\node[lbl, text width=6cm, align=center] at (4.8,-5.9)
  {(a) triangulation: known cameras $C_1,C_2,C_3$,
   unknown line $L$};

\end{scope}

% ---------- (b) resectioning: unchanged ----------
\begin{scope}[xshift=12.5cm]

\filldraw[plane, dashed]
  (1.251,-2.907) -- (3.349,-1.693) --
  (3.349,2.907) -- (1.251,1.693) -- cycle;

\draw[ray] (0.000,0.000) -- (5.566,-1.886);
\draw[ray] (0.000,0.000) -- (8.193,1.099);
\draw[wline, red!80!black]
  (5.172,-2.334) -- (8.587,1.547)
  node[pos=0, below left, lbl] {$L_1$};
\draw[iline, red!80!black]
  (1.347,-2.851) -- (2.978,2.692);

\draw[ray] (0.000,0.000) -- (7.940,-1.868);
\draw[ray] (0.000,0.000) -- (7.719,1.527);
\draw[wline, blue!75!black]
  (7.973,-2.377) -- (7.686,2.036)
  node[pos=0, below, lbl] {$L_2$};
\draw[iline, blue!75!black]
  (1.953,-2.501) -- (3.198,2.820);

\draw[ray] (0.000,0.000) -- (6.035,1.969);
\draw[ray] (0.000,0.000) -- (8.749,1.555);
\draw[wline, green!55!black]
  (5.628,2.031) -- (9.156,1.493)
  node[right, lbl] {$L_3$};
\draw[iline, green!55!black]
  (1.309,1.727) -- (3.349,-0.470);

\draw[ray] (0.000,0.000) -- (7.319,0.133);
\draw[ray] (0.000,0.000) -- (9.177,-1.357);
\draw[wline, orange!90!black]
  (7.040,0.357) -- (9.456,-1.581)
  node[right, lbl] {$L_4$};
\draw[iline, orange!90!black]
  (1.251,0.844) -- (3.349,-1.320);

\node[cenu] at (0.000,0.000) {};
\node[lbl, below left] at (0.000,0.000) {$C$ (unknown)};
\node[lbl, gray!80!black] at (3.5,-2.05) {$\PP^2$};

\node[lbl, text width=6cm, align=center] at (4.5,-5.6)
  {(b) resectioning: known lines~$L_1,\dots,L_4$,
   unknown camera $C$};

\end{scope}
\end{tikzpicture}
\caption{Triangulation and resectioning for lines. (a) In triangulation, the cameras are
known and the world line~$L$ is reconstructed from its images. (b) In resectioning, the
world lines $L_1,\dots,L_n$ are known and the camera~$C$ is recovered from the image
lines $\lambda_i=C(L_i)$ in a single image plane.}
\label{fig:tri-vs-res}
\end{figure}

For a fixed full-rank camera arrangement \(\bar{\mathcal C}\), its line multiview variety is
the closure of the image of the image-formation map:
\begin{equation}\label{eq:lmv}
\Gamma^{m,n}_{\bar{\mathcal C},\boldsymbol\ell}:=\overline{\operatorname{im}(\Upsilon_{\bar{\mathcal C}})}.
\end{equation}
Line multiview varieties and their ideals are studied in \cite{line-multiview,breiding2023line}.
For resectioning, we fix the world lines instead of the cameras. The distinction between the two reconstruction problems is illustrated in \Cref{fig:tri-vs-res}.

\begin{definition}
For a fixed line arrangement \(\overline{\mathbf L}\), let

\[
\Omega^{(m)}_{\overline{\mathbf L}} := \{(C_1,\ldots,C_m)\in \mathbb P(\operatorname{Hom}_{\CC}(\CC^4,\CC^3))^m \mid \operatorname{rank}(C_j)=3,\ \ker C_j\cap L_i=\emptyset \text{ for all }i,j\}.
\]
On this open set, every image \(C_jL_i\) is a line in \(\PP^2\), so we have a regular map
\[
\gamma^{(m)}_{\overline{\mathbf L}}:\Omega^{(m)}_{\overline{\mathbf L}}\longrightarrow(\PP^2)^{mn},\qquad (C_1,\ldots,C_m)\longmapsto (C_jL_i)_{i,j}.
\]
The \textbf{\(m\)-camera resectioning variety} associated with \(\overline{\mathbf{L}} \in (\mathrm{Gr}(1,\mathbb{P}^3))^n\) is the multiprojective variety
\begin{equation}
\Gamma^{m,n}_{\bar{\mathbf{L}}, \boldsymbol\ell} := \overline{\gamma^{(m)}_{\overline{\mathbf L}}(\Omega^{(m)}_{\overline{\mathbf L}})} \subseteq(\PP^2)^{mn}.
\end{equation}
\end{definition}
In line triangulation with known cameras, each world line can be reconstructed independently. In
line resectioning with known world lines, the cameras can likewise be solved for independently. We therefore restrict from now on to the one-camera case \(m=1\), which keeps the notation light
without changing the ideal-theoretic question.

\begin{definition}
Let
\[
\Omega_{\overline{\mathbf L}} := \{C\in \mathbb P(\operatorname{Hom}_{\CC}(\CC^4,\CC^3))\mid\operatorname{rank}(C)=3,\ \ker C\cap L_i=\emptyset \text{ for all } i\}.
\]
On this open set, every image \(CL_i\) is a line in \(\PP^2\), so we have a regular map
\[
\gamma_{\overline{\mathbf L}}:\Omega_{\overline{\mathbf L}}\longrightarrow(\PP^2)^n, \qquad C\longmapsto (CL_1,\ldots,CL_n).
\]
The \textbf{camera resectioning variety} for a given line arrangement \(\bar{\mathbf{L}} \in (\mathrm{Gr}(1,\mathbb{P}^3))^n\) is the multiprojective variety
\begin{equation}
R_{\bar{\mathbf{L}}} := \overline{\gamma_{\overline{\mathbf L}}(\Omega_{\overline{\mathbf L}})} \subseteq(\PP^2)^n.
\end{equation}
\end{definition}
From now on, assume \(n\geq6\) and that the world lines \(L_1,\ldots,L_n\)
are pairwise distinct. For each line \(L_i\subset\PP^3\), choose two points \(X_i,Y_i\in\PP^3\) spanning \(L_i\). We write $\ell_i\in\PP^2$ for a normal vector and
$\lambda_i:=\PP(\ker \ell_i^\top)\subset\PP^2$ for the corresponding projective image line.
For an admissible camera~$C(L_i)=\lambda_i$ is equivalent to
$$\ell_i^\top CX_i=\ell_i^\top CY_i=0.$$
The incidence equations are homogeneous in $C$, so we write them with any matrix representative. For an arbitrary projective matrix \(C\), these equations express only
\(C(L_i)\subseteq\ker(\ell_i^\top)\). Equality of projective image lines also requires \(C|_{L_i}\) to have rank \(2\). Let \(M_i(\ell_i)\) be the \(2\times 12\) matrix giving these two linear equations in the entries of \(C\). Equivalently, \(M_i=\ell_i^\top\otimes L_i^\top\), where \(L_i=[X_i\mid Y_i]\). We assemble the equations into the block matrix
\begin{equation}
M(\boldsymbol\ell)=\begin{bmatrix}
M_{1}\\
\vdots\\
M_{n}
\end{bmatrix}.
\end{equation}
From now on, let
\[
R:=\CC[\ell_{i,j}\mid 1\leq i\leq n,\ 1\leq j\leq 3]
\]
be the polynomial ring in the affine image-line coordinates, and let \(J\subset R\) be the ideal
generated by the maximal minors of \(M\). We also define the triple-concurrence ideal \(K\) as follows. For each triple \(\tau=\{i,j,k\}\subset[n]\), set
\[
K_\tau:=\left\langle \det[\ell_i\ \ell_j\ \ell_k]\right\rangle\subset R.
\]

For nonzero normal vectors $\ell_i,\ell_j,\ell_k$,
this determinant vanishes exactly when the corresponding projective lines have a common point. Then define
\[
K:=\bigcap_{\tau\in\binom{[n]}{3}}K_\tau.
\]
Thus \(V(K)\) is the locus where some triple of image lines is concurrent. Finally, we define the
saturated ideal
\[
I:=J:K^\infty.
\]

Both \(J\) and \(K\) are multihomogeneous in the image-line blocks, and
saturation preserves this property. Thus \(I\) is multihomogeneous as well.
The nullspace of \(M(\boldsymbol\ell)\) consists exactly of the vectorized matrices \(C=(c_{ab})\) 
satisfying
\begin{equation}
\ell_{i}^\top
\begin{bmatrix}
c_{11} & c_{12} & c_{13} & c_{14}\\
c_{21} & c_{22} & c_{23} & c_{24}\\
c_{31} & c_{32} & c_{33} & c_{34}
\end{bmatrix}X_i=\ell_{i}^\top
\begin{bmatrix}
c_{11} & c_{12} & c_{13} & c_{14}\\
c_{21} & c_{22} & c_{23} & c_{24}\\
c_{31} & c_{32} & c_{33} & c_{34}
\end{bmatrix}Y_i=0.
\end{equation}
The incidence equations also admit rank-deficient matrices. Consequently, \(V(J)\) may contain components not contained in the resectioning cone. The following example explains why saturation is needed.
\par

The zero set of \(J\) need not equal the resectioning cone. For example, choose a rank-\(1\)
camera whose kernel plane contains \(L_1\) and no other world line. Its image is a point \(p\).
The incidence equations allow an arbitrary image line \(\ell_1\) and arbitrary lines \(\ell_2,\ldots,\ell_n\) through \(p\). Varying \(p\) gives a locus of dimension \(2+2+(n-1)=n+3\) in the multiprojective zero set, or \(2n+3\) in the affine zero set. For \(n>8\), this exceeds the resectioning dimensions \(11\) and \(n+11\), respectively, proved below. Thus the main theorem concerns the saturated ideal \(I=J:K^\infty\), not the unsaturated ideal \(J\). 

Now, we impose the following sufficient general-position conditions to control degenerate cameras and ensure generic camera identifiability.
\begin{definition}\label{def:generalPosition}
We say that a configuration of lines $\overline{\mathbf{L}}$ in $\PP^3$ is in \emph{strong general position} (or simply in general position throughout this paper) if
\begin{itemize}
    \item No four world lines lie in a plane.
    \item No three world lines pass through a common point.
    \item No line in \(\PP^3\) meets \(n-1\) of the lines \(L_i\), where equality with one of the \(L_i\) is counted as meeting that line.
    \item For a general camera \(C\in\Omega_{\overline{\mathbf L}}\), \(\operatorname{rank} M(CL_1,\ldots,CL_n)=11\).
\end{itemize}
\end{definition}

\begin{figure}[ht]\centering
\begin{tikzpicture}[scale=0.8,
  wline/.style={line width=1pt},
  wl1/.style={red!80!black},
  wl2/.style={blue!75!black},
  wl3/.style={green!55!black},
  wl4/.style={orange!90!black},
  wl5/.style={violet},
  kernel/.style={fill=violet!9, draw=violet!50, line width=0.4pt},
  cen/.style={circle, fill=black, inner sep=1.5pt},
  pt/.style={circle, fill=violet!70!black, inner sep=1.1pt},
  lbl/.style={font=\small, inner sep=1.5pt}]

% ---------- (a) four coplanar lines ----------
\begin{scope}

\fill[kernel] (0,0)--(4.6,0)--(5.8,2.4)--(1.2,2.4)--cycle;

\node[lbl, violet!70!black] at (5.2,0.4) {$H$};

\draw[wline, wl1] (0.4,0.5)--(3.6,1.0)
  node[pos=0, left, lbl]{$L_1$};

\draw[wline, wl2] (1.0,0.2)--(2.1,2.2)
  node[above, lbl, xshift=4mm, yshift=-4mm]{$L_2$};

\draw[wline, wl3] (2.4,0.25)--(5.1,1.85)
  node[above right, lbl]{$L_3$};

\draw[wline, wl4] (4.2,0.35)--(3.3,2.2)
  node[above, lbl, xshift=4mm, yshift=-4mm]{$L_4$};

\draw[wline, gray] (0.6,2.95)--(2.4,3.55)
  node[right, lbl]{$L_5$};

\draw[wline, gray] (3.6,3.1)--(5.4,3.55)
  node[right, lbl]{$L_6$};

\node[lbl] at (2.9,-0.75) {(a) four coplanar lines};

\end{scope}

% ---------- (b) three concurrent lines ----------
\begin{scope}[xshift=7.4cm]

\draw[wline, wl1] (0.3,0.2)--(3.7,1.8)
  node[right, lbl]{$L_1$};

\draw[wline, wl2] (0.8,2.4)--(3.2,-0.4)
  node[pos=0, above, lbl]{$L_2$};

\draw[wline, wl3] (0.2,1.3)--(3.8,0.7)
  node[right, lbl]{$L_3$};

\draw[wline, gray] (0.5,2.9)--(2.6,3.3)
  node[right, lbl]{$L_4$};

\node[cen] at (2,1) {};
\node[lbl, above right] at (2,1) {$O$};

\node[lbl] at (2.2,-0.75) {(b) three concurrent lines};

\end{scope}

% ---------- (c) a line meeting n-1 world lines ----------
\begin{scope}[xshift=14.6cm]

\draw[wline, dashed, violet!70!black] (-0.2,0.77)--(5.2,1.63)
  node[right, lbl]{$T$};

\draw[wline, wl1] (0.45,0.1)--(0.75,1.7)
  node[above, lbl]{$L_1$};

\draw[wline, wl2] (1.9,0.25)--(1.1,1.85)
  node[pos=0, below, lbl]{$L_2$};

\draw[wline, wl3] (2.1,0.3)--(2.75,1.9)
  node[above, lbl]{$L_3$};

\draw[wline, wl4] (3.75,0.4)--(2.95,2.0)
  node[pos=0, below, lbl]{$L_4$};

\draw[wline, wl5] (3.95,0.6)--(4.5,2.15)
  node[above, lbl]{$L_5$};

\draw[wline, gray] (3.3,2.85)--(5.0,3.2)
  node[right, lbl]{$L_6$};

\foreach \x in {0.6,1.5,2.4,3.3,4.2} {
  \node[pt] at (\x,{0.8+0.16*\x}) {};
}

\node[lbl] at (2.5,-0.75)
  {(c) a line $T$ meeting $n-1$ world lines};

\end{scope}

\end{tikzpicture}
\caption{The configurations excluded by \Cref{def:generalPosition}. In each case there is a
degenerate camera whose incidence equations are satisfied by a configuration of image lines
with no concurrent triple, so the saturation cannot remove it: (a) a rank-one camera with
kernel plane $H$ leaves $\ell_1,\dots,\ell_4$ free and forces only $\ell_5,\ell_6$ through
its image point; (b) a rank-three camera centered at $O$ maps $L_1,L_2,L_3$ to points,
leaving $\lambda_1,\lambda_2,\lambda_3$ free subject to one incidence each; (c) a rank-two
camera with kernel $T$ maps $L_1,\dots,L_5$ to points of its image line and only $L_6$ onto
it.}
\label{fig:general-position}
\end{figure}
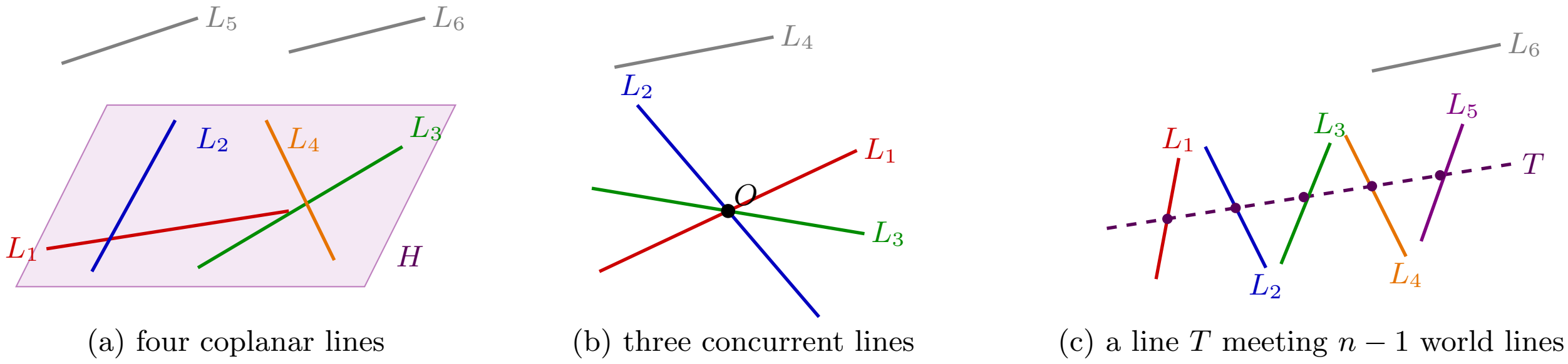

The term \emph{general position} always refers to the four conditions above, together
with the standing assumptions $n\geq 6$ and $L_i$ pairwise distinct. 
The first assumption allows us to exclude rank-one cameras outside the triple-concurrence locus,
while the second is used in the rank-three smoothing argument.
The no-\((n-1)\)-secant condition is used only to exclude rank-\(2\) cameras on the open set where no three image lines meet. It is a generic condition for \(n\geq 6\): the Grassmannian of lines in \(\PP^3\) has dimension \(4\), and meeting a fixed general line imposes one Schubert condition. \Cref{fig:general-position} illustrates the geometric configurations excluded by
the first three assumptions. The last condition says that the camera is generically identifiable from the image lines. The rank-eleven locus is open in the joint parameters \((\overline{\mathbf L},C)\). Its nonemptiness for the fixed world-line configuration is an explicit hypothesis of the theorem. This is also a generic condition for \(n\geq 6\). Indeed, take $C=(I_3\mid 0)$ and $L_i=\mathbb P(\operatorname{span}\{X_i,Y_i\})$, where
\[
\begin{array}{c|c|c}
i & X_i^\top & Y_i^\top \\ \hline
1 & (1,0,1,0) & (0,1,0,1)\\
2 & (1,0,1,0) & (0,1,1,0)\\
3 & (0,1,0,0) & (0,0,1,0)\\
4 & (0,0,1,1) & (1,0,0,0)\\
5 & (1,0,0,1) & (0,1,1,1)\\
6 & (1,1,0,0) & (0,0,1,0)
\end{array}
\]
The vectors $\ell_i=(CX_i)\times(CY_i)$ are all nonzero, and deleting row $12$ and column $11$ of $M(\boldsymbol\ell)$ gives a minor of determinant $1$. Since $M(\boldsymbol\ell)\operatorname{vec}(C)=0$, the matrix therefore has rank eleven. This exhibits a nonempty rank-eleven open locus in the irreducible parameter space of world-line configurations and admissible cameras. Consequently, for a general world-line configuration, a general admissible camera gives rank eleven. 

For $n>6$, adjoining further world lines preserves this nonzero minor. This example is used only to establish nonemptiness of the rank-eleven locus; it is not required to satisfy the other general-position assumptions. 

We use \(K\) only for the triple-concurrence ideal of the image lines; it is unrelated to the
intrinsic calibration matrix notation sometimes used in camera geometry. The saturation by \(K\)
is the key distinction between \(J\) and \(I\): it removes the degenerate-camera components that
lie over the triple-concurrence locus while retaining the full-rank resectioning component.

Our main theorem is the following.
\begin{theorem}\label{thm:vanishing-ideal}
  If the \(L_i\) are in general position, then the ideal \(I=J:K^\infty\) is the vanishing ideal of the multiprojective variety \(R_{\bar{\mathbf{L}}}\).
\end{theorem}

The proof has the same broad shape as \cite[Theorem 1.1]{breiding2023line}: we first identify the zero set, then prove radicality, and finally pass from the affine cone to the multiprojective variety. The new point is that the line resectioning equations must be saturated before this strategy works.

\section{Line Resectioning Ideals}\label{sec:zeroset}

We work in the polynomial ring \(R\) in the affine image-line coordinates defined
above, and write~\(\widehat{R}_{\overline{\mathbf L}}\) for the affine multicone over \(R_{\overline{\mathbf L}}\). We also denote 
\begin{equation}
    X_{\bar{\mathbf{L}}}:=\{\boldsymbol\ell=(\ell_{1},\ldots,\ell_{n})\in \widehat{R}_{\bar{\mathbf{L}}}~|~\ell_j\neq 0\text{ for }1\leq j\leq n\}.
\end{equation}

The first main step is set-theoretic. We prove that the saturation removes the degenerate-camera
components of \(V(J)\) but does not remove the full-rank resectioning component. The proof is organized so that boundary points of the affine cone are handled by closedness, rather than by assuming that every boundary point is itself realized by a full-rank camera.
We first introduce the notation used below. 
Let \(\widetilde\Omega_{\overline{\mathbf L}}\subset\mathbb C^{3\times4}\) be the inverse image
of \(\Omega_{\overline{\mathbf L}}\) under projectivization. It is a nonempty open subset of the
affine space of camera matrices. The map
\[
F:\widetilde\Omega_{\overline{\mathbf L}}\times(\mathbb C^*)^n \longrightarrow(\mathbb C^3)^n, \qquad F(\widetilde C,\lambda)=\bigl(\lambda_i((\widetilde CX_i)\times(\widetilde CY_i))\bigr)_{i=1}^n
\]
is regular. Set \(\Gamma=\operatorname{im}(F)\). Its source is irreducible, so \(\Gamma\)
is irreducible. Allowing all nonzero scales makes this image independent of the representatives of the projective camera. By the definition of the multiprojective image and its affine cone,
\[
\widehat R_{\overline{\mathbf L}}=\overline{\Gamma}.
\]

We recall some standard properties of saturation
and include a proof for completeness. For the
primary decomposition formula used below, see
\cite[Lemma~2.4]{EHV1992}.
\begin{lemma}\label{lem:saturation-properties}
Let \(R\) be a Noetherian ring, let \(J,K\subseteq R\) be ideals, and set \(I=J:K^\infty\). Then no associated prime of \(R/I\) contains \(K\). Moreover, \(I_g=J_g\) for every \(g\in K\), and \(V(I)\setminus V(K)\) is dense in \(V(I)\).
\end{lemma}
\begin{proof}
Let $J=Q_1\cap\dots\cap Q_r$ be a minimal primary decomposition with
$\mathfrak p_i=\sqrt{Q_i}$. Since colon ideals distribute over intersections,
$J:K^\infty=\bigcap_i (Q_i:K^\infty)$. If $K\subseteq\mathfrak p_i$, then~$K^N\subseteq Q_i$
for some~$N$, so $Q_i:K^\infty=R$. If $K\not\subseteq\mathfrak p_i$, pick $k\in K\setminus
\mathfrak p_i$; then $k^mf\in Q_i$ forces $f\in Q_i$ because $Q_i$ is primary, so
$Q_i:K^\infty=Q_i$. Hence
\[
I=J:K^\infty=\bigcap_{K\not\subseteq\mathfrak p_i} Q_i .
\]
 This is a primary decomposition of $I$, so every associated prime of $R/I$ is one of the $\mathfrak p_i$ with $K\not\subseteq\mathfrak p_i$,
which is the first assertion.

For $g\in K$ we have $J_g\subseteq I_g$ since $J\subseteq I$. Conversely, if $f\in I$ then
$K^mf\subseteq J$ for some $m$, so~$g^mf\in J$ and $f/1\in J_g$. Thus $I_g=J_g$.

For the last assertion, by the second one $V(I)$ and $V(J)$ agree on the complement of
$V(K)$, so~$V(I)\setminus V(K)=V(J)\setminus V(K)$. Over an algebraically closed field,
$V(J:K^\infty)=\overline{V(J)\setminus V(K)}$ see~\cite[Ch.~4, \S4, Thm.~10]{CoxIdeals}, hence
$V(I)=\overline{V(I)\setminus V(K)}$.
\end{proof} 

Set
\[
U:=\operatorname{Spec}(R)\setminus V(K).
\]
Thus \(U\) is the locus where no triple of the image lines has a common intersection point.
We begin with a geometric observation about common
transversals of three world lines.
\begin{lemma}\label{lem:triple-transversals}
Let $L_a,L_b,L_c\subset\PP^3$ be distinct lines, no three concurrent. The set of points $O\in\PP^3$ lying on a common transversal of $L_a,L_b,L_c$ is a proper closed subset of $\PP^3$.
\end{lemma} 
\begin{proof}
The union of the common transversals of $L_a,L_b,L_c$ is closed, because it is the image under a
projective projection of the closed incidence correspondence
\[
\{(O,\Lambda)\mid O\in\Lambda,\ \Lambda\cap L_a\neq\emptyset,\ \Lambda\cap L_b\neq\emptyset,\ \Lambda\cap L_c\neq\emptyset\} \subset \PP^3\times \Gr(1,\PP^3).
\]
To see that this union is proper, we distinguish
two cases. If two of the lines meet at \(P\), let \(H\) be their spanning plane.
Every transversal to those two either lies in \(H\) or passes through \(P\). The third line does not contain \(P\), so every common transversal of the second kind lies in the plane spanned by \(P\) and the third line. Their union is therefore contained in at most two planes. If the three lines are pairwise skew, they lie
on a unique smooth quadric \cite[Lemma~1.9]{line-multiview}. Any common transversal meets the three lines in three distinct points and is therefore contained in this quadric. Hence the union of the common transversals is again a proper subset of $\PP^3$.
\end{proof}
We use this observation to prove the first inclusion
between the resectioning cone and the zero set of
the saturated ideal.
\begin{lemma}\label{lem:cone-contained-in-saturation}
If the world lines are in general position, then
\[
\widehat{R}_{\bar{\mathbf L}}\subseteq V(I).
\]
\end{lemma}

\begin{figure}[ht]\centering
\begin{tikzpicture}[scale=0.72,
  wline/.style={line width=1pt}, iline/.style={line width=1.1pt},
  wl1/.style={red!80!black}, wl2/.style={blue!75!black}, wl3/.style={green!55!black},
  ray/.style={gray!60, line width=0.35pt},
  plane/.style={fill=gray!14, draw=gray!55, line width=0.4pt},
  cen/.style={circle, fill=black, inner sep=1.5pt},
  pt/.style={circle, fill=violet!70!black, inner sep=1.1pt},
  lbl/.style={font=\small, inner sep=1.5pt}]
\coordinate (O) at (0,0);
\coordinate (PA) at (1.251,-2.907); \coordinate (PB) at (3.349,-1.693);
\coordinate (PC) at (3.349,2.907);  \coordinate (PD) at (1.251,1.693);
\coordinate (q) at (2.580,0.484); \coordinate (Tfar) at (8.771,1.645);
\coordinate (A1) at (6.079,0.561); \coordinate (B1) at (5.272,1.568); \coordinate (P1) at (5.675,1.065);
\coordinate (Ai1) at (2.857,0.264); \coordinate (Bi1) at (2.320,0.690);
\coordinate (A2) at (6.168,-0.363); \coordinate (B2) at (7.505,2.928); \coordinate (P2) at (6.836,1.282);
\coordinate (Ai2) at (2.466,-0.145); \coordinate (Bi2) at (2.681,1.046);
\coordinate (A3) at (7.220,0.240); \coordinate (B3) at (8.774,2.761); \coordinate (P3) at (7.997,1.500);
\coordinate (Ai3) at (2.409,0.080); \coordinate (Bi3) at (2.739,0.862);
\filldraw[plane] (PA)--(PB)--(PC)--(PD)--cycle;
\node[lbl, gray!80!black] at ($(PB)+(0.15,-0.35)$) {$\PP^2$};
\foreach \i in {1,2,3} {\draw[ray] (O)--(A\i); \draw[ray] (O)--(B\i);}
\draw[wline, dashed, violet!70!black] (O)--(Tfar) node[right, lbl]{$T$};
\draw[wline, wl1] ($(A1)!-0.15!(B1)$)--($(A1)!1.15!(B1)$) node[above, lbl]{$L_1$};
\draw[wline, wl2] ($(A2)!-0.1!(B2)$)--($(A2)!1.1!(B2)$) node[above, lbl]{$L_2$};
\draw[wline, wl3] ($(A3)!-0.15!(B3)$)--($(A3)!1.15!(B3)$) node[above right, lbl]{$L_3$};
\foreach \i in {1,2,3} {\node[pt] at (P\i) {};}
\draw[iline, wl1] ($(Ai1)!-0.6!(Bi1)$)--($(Ai1)!1.6!(Bi1)$) node[pos=0, below right, lbl]{$\lambda_1$};
\draw[iline, wl2] ($(Ai2)!-0.4!(Bi2)$)--($(Ai2)!1.4!(Bi2)$) node[pos=1, above, lbl]{$\lambda_2$};
\draw[iline, wl3] ($(Ai3)!-0.5!(Bi3)$)--($(Ai3)!1.5!(Bi3)$) node[pos=1, right, lbl]{$\lambda_3$};
\node[pt] at (q) {}; \node[lbl, violet!70!black, below=2pt] at (q) {$q$};
\node[cen] at (O) {}; \node[lbl, below] at (O) {$O$};
\end{tikzpicture}\caption{Three image lines $\lambda_1,\lambda_2,\lambda_3$ are concurrent if and only if the
camera center $O$ lies on a common transversal $T$ of $L_1,L_2,L_3$: the common point $q$
is the image of $T$. Since the common transversals of three lines sweep out a proper closed
subset of $\PP^3$, a general admissible camera produces no concurrent triple.}
\label{fig:transversal}
\end{figure}
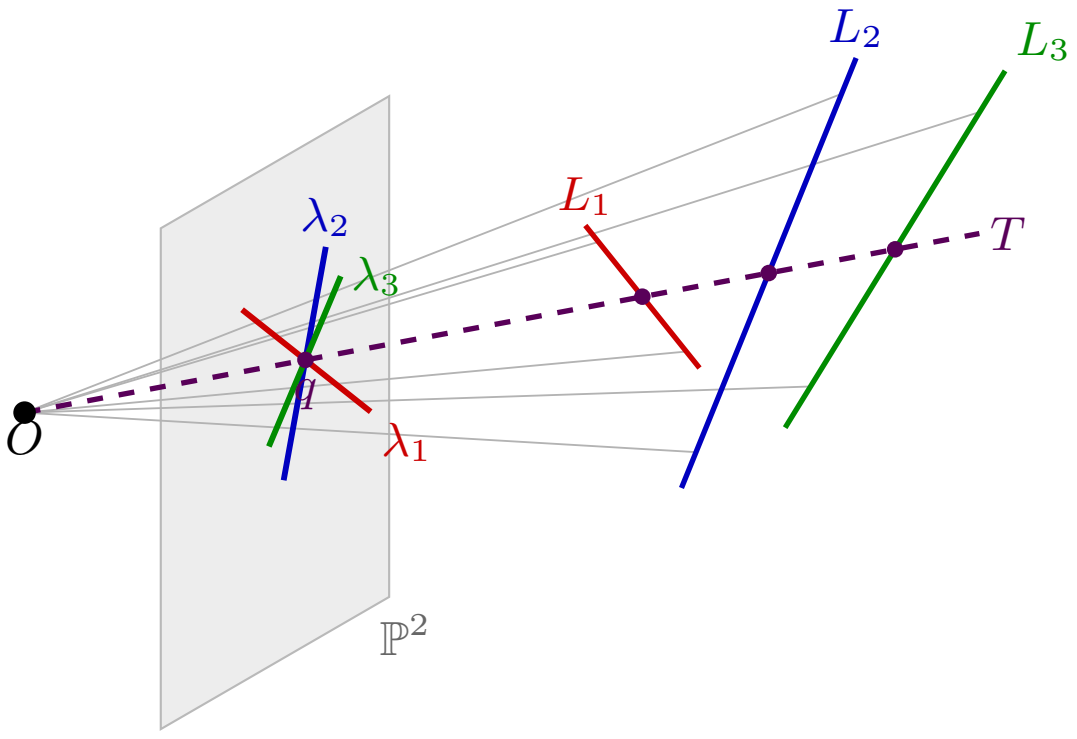

\begin{proof}
We first prove that
\[
\widehat{R}_{\bar{\mathbf{L}}}\subseteq V(J).
\]
It is enough to check this on \(\Gamma\), since \(V(J)\) is closed. Let \(\ell=(\ell_1,\dots,\ell_n)\in \Gamma\), so there is a full-rank camera \(C\in\Omega_{\overline{\mathbf L}}\) such that \(\ell_i\) is a normal vector representing \(C(L_i)\) for all \(i\). Equivalently,
\[
\ell_i^\top C X_i=\ell_i^\top C Y_i=0,\qquad i=1,\dots,n.
\]
Hence \(\mathrm{vec}(C)\) lies in the kernel of \(M(\boldsymbol\ell)\), so \(M(\boldsymbol\ell)\) has rank at most \(11\). Therefore all maximal minors of \(M(\boldsymbol\ell)\) vanish, and thus \(\boldsymbol\ell\in V(J)\). Since
\(\widehat R_{\overline{\mathbf L}}=\overline{\Gamma}\), we obtain
\[
\widehat{R}_{\bar{\mathbf{L}}}\subseteq V(J).
\]
We now show that, in fact
\[
\widehat{R}_{\bar{\mathbf{L}}}\subseteq V(I).
\]
Let
\[
\Gamma_U:=\Gamma\cap U.
\]
The no-triple-concurrence condition is open on \(\Gamma\), and it is nonempty for a general full-rank camera. Indeed, for each triple of world lines, triple concurrence of the corresponding image lines is a closed condition on \(\Omega_{\overline{\mathbf L}}\). It is also a proper condition. To see this, fix a triple \(\{a,b,c\}\). For a camera center \(O\) avoiding \(L_a,L_b,L_c\), the projected lines \(CL_a,CL_b,CL_c\) are concurrent if and only if there is a line through \(O\) meeting all three world lines \(L_a,L_b,L_c\): such a line is the back-projection of the image concurrence point. This correspondence is illustrated in \Cref{fig:transversal}. By Lemma~\ref{lem:triple-transversals}, the union of these common transversals is a proper closed subset of $\PP^3$.

Hence we may choose a center \(O\) outside this subset and outside the three lines, giving a full-rank camera for which this triple does not project to concurrent image lines. Since there are only finitely many triples, the complement is a nonempty open subset of \(\Omega_{\overline{\mathbf L}}\). Since \(\Gamma\) is irreducible, \(\Gamma_U\) is dense in \(\Gamma\), hence
\[
\overline{\Gamma_U}=\widehat R_{\overline{\mathbf L}}.
\]
For any \(\boldsymbol\ell\in\Gamma_U\), we already know \(\boldsymbol\ell\in V(J)\), and there is some \(g\in K\) with
\(g(\boldsymbol\ell)\neq 0\). On the principal open \(D(g)\), the saturation does not change the ideal:
\[
I_g=(J:K^\infty)_g=J_g.
\]
Thus \(\boldsymbol\ell\in V(I)\). Hence \(\Gamma_U\subseteq V(I)\), and since \(V(I)\) is closed,
\[
\widehat{R}_{\bar{\mathbf{L}}}\subseteq V(I).
\]
\end{proof}
It remains to prove that \(V(I)\subseteq \widehat{R}_{\bar{\mathbf{L}}}\). Before proving the full statement, we will first prove via smoothing that this containment holds for \(\ell\) corresponding to the image of a rank \(3\) matrix.
\begin{lemma}\label{lem:rank-three-smoothing}
Suppose the world lines are pairwise distinct and no three
pass through a common point. Let \(\widetilde C:\mathbb C^4\to\mathbb C^3\) be a rank \(3\) matrix representing a projective transformation \(C\), and let~\(\ell=(\ell_1,\ldots,\ell_n)\in(\mathbb C^3\setminus\{0\})^n\)
satisfy
\[
\ell_i^\top \widetilde CX_i=\ell_i^\top \widetilde CY_i=0, \qquad i=1,\ldots,n.
\]
Then
\[
\boldsymbol\ell\in\widehat{R}_{\bar{\mathbf L}}.
\]
\end{lemma}

\begin{proof}
Throughout this proof, we represent the projective class of a nonzero vector \(v\), as \([v]\). Set
\[
H_i:=\ker(\ell_i^\top)\subset\mathbb C^3, \qquad \lambda_i:=\mathbb P(H_i)\subset\mathbb P^2.
\]
Thus \(\ell_i\) is the given normal vector and \(\lambda_i\) is the corresponding projective image line.

Let
\[
O:=\mathbb P(\ker \widetilde C)
\]
be the camera center, and set
\[
S:=\{i\mid O\in L_i\}.
\]
If \(i\notin S\), then \(C|_{L_i}\) does not collapse \(L_i\), and the equations above imply
\[
C(L_i)=\lambda_i.
\]
It remains to handle the indices in \(S\). By the general-position assumption that no three world lines meet at one point, \(|S|\leq 2\). If \(S=\emptyset\), then \(C\in\Omega_{\bar{\mathbf L}}\) and the previous equalities already give~\(\boldsymbol\ell\in\widehat R_{\overline{\mathbf L}}\). Thus assume \(S\neq\emptyset\).

Choose a nonzero vector \(o\in\ker\widetilde C\). For each \(i\in S\), choose 
\[
r_i\in\mathbb C^4\quad\text{with}\quad [r_i]\in L_i\setminus\{O\}, \qquad q_i:=\widetilde Cr_i\in H_i.
\]
Then \(q_i\neq0\), because \(r_i\notin\ker\widetilde C\).
Choose a nonzero vector \(u\in\bigcap_{i\in S}H_i\).
Such a vector exists because \(1\leq |S|\leq2\) and each
\(H_i\) is a two-dimensional subspace of \(\mathbb C^3\).
Let
\[
B:=\{i\in S\mid u\sim q_i\}.
\]
For each \(i\in B\), choose a vector \(w_i\in H_i\) not proportional to \(q_i\). Since \(|S|\leq2\) and the lines \(L_i\) are distinct, the vectors \(o\) and the chosen \(r_i\) for \(i\in B\) are linearly independent. Hence we may choose a linear map \(A:\mathbb C^4\to\mathbb C^3\) such that
\[
A(o)=u, \qquad A(r_i)=w_i\quad\text{for }i\in B.
\]
Set
\[
\widetilde C_t:=\widetilde C+tA
\]
and define the projective matrix \(C_t\) accordingly. \Cref{fig:smoothing} illustrates the
induced deformation of the image lines. \begin{figure}[ht]\centering
\begin{tikzpicture}[scale=0.9,
  iline/.style={violet!80!black, line width=1.1pt},
  plane/.style={fill=gray!14, draw=gray!55, line width=0.4pt},
  pt/.style={circle, fill, inner sep=1.1pt},
  lbl/.style={font=\small, inner sep=1.5pt}]
% ---------- (a) case u, q_i independent ----------
\begin{scope}
\filldraw[plane] (-1.6,-1.1) rectangle (4.6,3.1);
\coordinate (u) at (0,0); \coordinate (qi) at (2.6,0.78);
\draw[iline] ($(u)!-0.3!(qi)$)--($(u)!1.6!(qi)$) node[right, lbl]{$\lambda_i$};
\foreach \t/\col in {1/gray!45, 0.55/gray!60, 0.25/gray!80} {
  \coordinate (qt) at ($(qi)+(0,{1.9*\t})$);
  \draw[line width=0.6pt, \col] ($(u)!-0.2!(qt)$)--($(u)!1.3!(qt)$);
  \node[pt, \col] at (qt) {};
}
\node[lbl, gray!80!black, anchor=south west] at ($(u)!1.3!($(qi)+(0,1.9)$)$) {$C_t(L_i)$};
\node[lbl, anchor=west] at ($(qi)+(0.15,1.05)$) {$q_i+tAr_i$};
\draw[-stealth, gray!80!black] ($(qi)+(-0.3,1.75)$) -- ($(qi)+(-0.3,0.3)$) node[midway, left, lbl, gray!80!black]{$t\to0$};
\node[pt, violet!80!black] at (qi) {}; \node[lbl, below right] at (qi) {$q_i=Cr_i$};
\node[pt, violet!80!black] at (u) {}; \node[lbl, below=2pt] at (u) {$[u]=C_t(O)$};
\node[lbl, text width=5.8cm, align=center] at (1.5,-1.6) {(a) $u\not\sim q_i$};
\end{scope}
% ---------- (b) case u ~ q_i ----------
\begin{scope}[xshift=7.8cm]
\filldraw[plane] (-1.6,-1.1) rectangle (4.6,3.1);
\coordinate (u) at (0,0); \coordinate (wi) at (2.6,0.78);
\draw[iline] ($(u)!-0.3!(wi)$)--($(u)!1.6!(wi)$);
\foreach \t/\col in {1/gray!45, 0.55/gray!60, 0.25/gray!80} {
  \node[pt, \col] at ($(u)!\t!(wi)$) {};
}
\node[pt, violet!80!black] at (wi) {}; \node[lbl, below right] at (wi) {$w_i$};
\node[pt, violet!80!black] at (u) {}; \node[lbl, below=2pt] at (u) {$[u]=[q_i]$};
\node[lbl, anchor=south] at ($(u)!0.55!(wi)+(0,0.12)$) {$q_i+t w_i$};
\node[lbl, violet!80!black, anchor=south west] at ($(u)!1.3!(wi)+(0,0.08)$) {$C_t(L_i)=\lambda_i$};
\node[lbl, text width=5.8cm, align=center] at (1.5,-1.6) {(b) $u\sim q_i$, with $Ar_i=w_i\in H_i$};
\end{scope}
\end{tikzpicture}
\caption{The smoothing argument of \Cref{lem:rank-three-smoothing}, seen in the image plane.
The center $O$ of $C$ lies on $L_i$, so~$C$ collapses $L_i$ to the point $q_i=Cr_i$ on the
prescribed line $\lambda_i=\PP(H_i)$. The perturbed cameras $\widetilde C_t=\widetilde C+tA$ with~$Ao=u\in H_i$
send $O$ to $[u]$ and $r_i$ to $q_i+tAr_i$, so $C_t(L_i)$ is the line through $[u]$ and
$[q_i+tAr_i]$, which converges to $\lambda_i$.}
\label{fig:smoothing}
\end{figure}
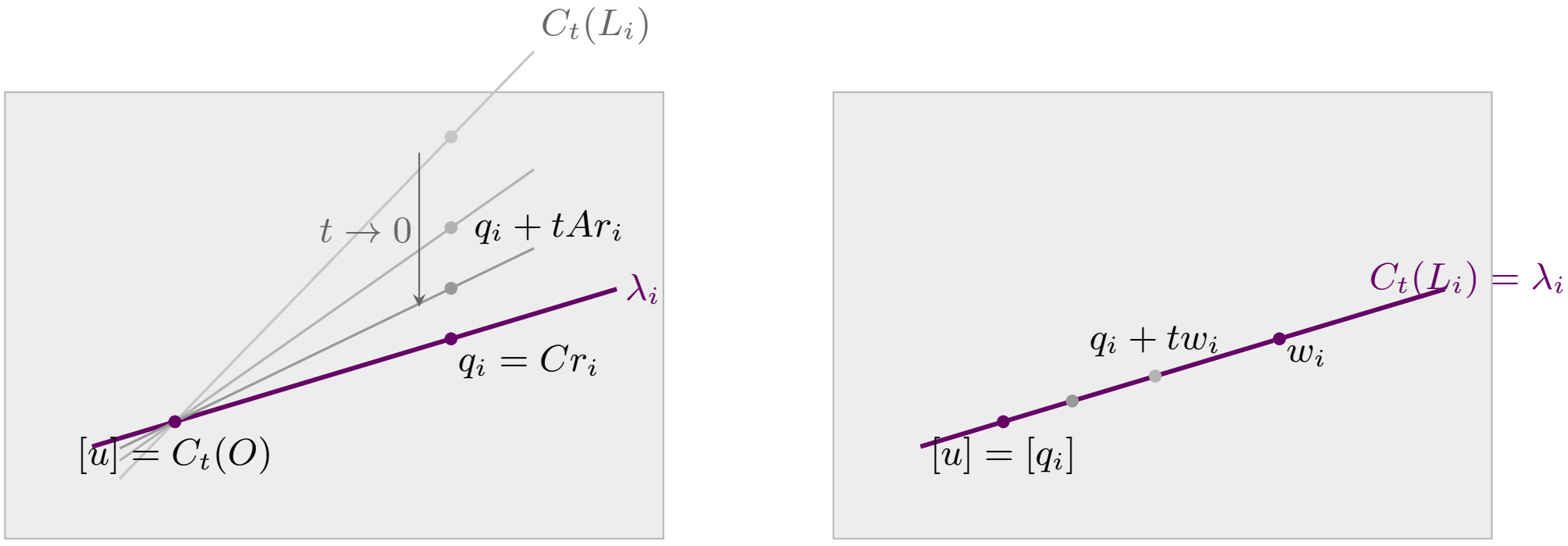 For all sufficiently small \(t\neq0\), the matrix \(\widetilde C_t\) has rank \(3\). Its center avoids every~\(L_i\): this is clear by continuity for \(i\notin S\) (the set of full-rank matrices whose center avoids
a fixed line is open), while for \(i\in S\) the two vectors
\[
\widetilde C_t(o)=tu, \qquad \widetilde C_t(r_i)=q_i+tA(r_i)
\]
are linearly independent by the choice of \(u\), and, when \(u\sim q_i\), by the choice of \(A(r_i)=w_i\). Thus~\(C_t\in\Omega_{\bar{\mathbf L}}\) for \(t\neq0\) sufficiently small.

For \(i\notin S\), we have \(C_t(L_i)\to C(L_i)=\lambda_i\). For \(i\in S\), the line \(C_t(L_i)\) is spanned by \([u]\) and~\([q_i+tA(r_i)]\). If \(u\not\sim q_i\), these lines converge to \( \mathbb P(\operatorname{span}\{u,q_i\})=\lambda_i\). If \(u\sim q_i\), then \(i\in B\), and the lines converge to \( \mathbb P(\operatorname{span}\{q_i,w_i\})=\lambda_i\). Hence the image-line configurations of the full-rank cameras \(C_t\in\Omega_{\bar{\mathbf L}}\) converge projectively to \((\lambda_1,\ldots,\lambda_n)\). Equivalently, after choosing affine representatives and rescaling each coordinate by a scalar depending on \(t\), we get points of \(\Gamma\) converging to the fixed affine tuple \(\ell\). Therefore
\[
\boldsymbol\ell\in\widehat{R}_{\overline{\mathbf L}}.
\]
\end{proof}
We are now ready to prove the set-theoretic equality. The forward inclusion has already been established. For the reverse inclusion on \(U\), the rank-three case follows from the smoothing lemma. We then show directly that rank-two and rank-one matrices cannot satisfy the incidence equations on \(U\) under our general-position assumptions. Finally, we extend the inclusion by density.
\begin{lemma}\label{lem:saturated-zero-set}
If the lines \(\overline{\mathbf{L}}\) are in general position, then the affine cone over the line resectioning variety satisfies
\[
\widehat{R}_{\bar{\mathbf{L}}}=V(I).
\]
Further, \(X_{\bar{\mathbf{L}}}\) is a Zariski dense subset of \(\widehat{R}_{\bar{\mathbf{L}}}\).
\end{lemma}

\begin{proof}
By \Cref{lem:cone-contained-in-saturation}, \(\widehat{R}_{\bar{\mathbf L}}\subseteq V(I)\).
It remains to prove the reverse inclusion
\[
V(I)\subseteq\widehat{R}_{\bar{\mathbf L}}.
\]
We first prove
\[
V(I)\cap U\subseteq \widehat{R}_{\overline{\mathbf L}}.
\]
By \Cref{lem:saturation-properties}, \(V(I)\cap U\) is dense in \(V(I)\). Since \(\widehat R_{\bar{\mathbf L}}\) is closed, it therefore suffices to prove the inclusion on \(U\).
Let \(\boldsymbol\ell\in V(I)\cap U\). Since \(J\subseteq I\), we have \(\boldsymbol\ell\in V(J)\), so there exists a projective matrix \(C\) such that
\[
M(\boldsymbol\ell)\,\mathrm{vec}(C)=0.
\]
Equivalently,
\[
\ell_i^\top C X_i=\ell_i^\top C Y_i=0,\qquad i=1,\dots,n.
\]
Because \(\boldsymbol\ell\in U\), every triple determinant is nonzero. In particular, each
\(\ell_i\) is nonzero and represents an image line, and no three of these lines have a common intersection point. This is the precise place where the saturation is used.

For each $i$, let $\lambda_i:=\mathbb P(\ker(\ell_i^\top))$ be the projective image line represented by $\ell_i$. We distinguish cases according to \(\operatorname{rank}(C)\).

\medskip
\noindent
\textbf{Case 1: \(\operatorname{rank}(C)=3\).}
Since \(\boldsymbol\ell\in U\), every image-line block \(\ell_i\) is nonzero. The incidence equations therefore satisfy the hypotheses of \Cref{lem:rank-three-smoothing}, which gives \(\boldsymbol\ell\in\widehat{R}_{\bar{\mathbf L}}\).

\medskip
\noindent
\textbf{Case 2: \(\operatorname{rank}(C)=2\).}
Let
\[
L' := \ker C \subset \mathbb P^3, \qquad \lambda' := \operatorname{im} C \subset \mathbb P^2.
\]

Then $L'$ and $\lambda'$ are lines.
Since $\boldsymbol\ell\in U$, at most one $\lambda_i$ equals $\lambda'$; otherwise two coincident image lines and any third would be concurrent.
Let
\[
E:=\{i\mid \lambda_i=\lambda'\}, \qquad |E|\leq 1.
\]
For every \(j\notin E\), the line \(L_j\) must meet \(L'\). Indeed, if
\[
L_j\cap L'=\emptyset,
\]
then the restriction \(C|_{L_j}\) maps \(L_j\) onto \(\lambda'\). The equations \(\ell_j^\top C X_j=\ell_j^\top C Y_j=0\) would then force~\(\lambda_j=\lambda'\), contradicting \(j\notin E\). Thus \(L'\) meets every \(L_j\) with \(j\notin E\), possibly by containing one of them. Since \(|E|\leq 1\), the line \(L'\) meets at least \(n-1\) of the world lines. This contradicts the
no-\((n-1)\)-secant condition in the definition of general position. Hence the rank-\(2\) case cannot occur on \(U\).

\medskip
\noindent
\textbf{Case 3:} $\operatorname{rank}(C)=1$.
Let
\[
H:=ker C\subset\mathbb P^3,
\]
and let $p\in\mathbb P^2$ be the unique point of $\operatorname{im}C)$. Since no four world lines lie in a plane, at most three of the $L_i$ are contained in $H$. As $n\geq6$, at least three world lines are not contained in $H$.

For each $i$ with $L_i\not\subset H$, at least one of $\widetilde CX_i,\widetilde CY_i$ is nonzero and spans $\operatorname{im}\widetilde C$. The incidence equations
\[
\ell_i^\top CX_i=\ell_i^\top CY_i=0
\]
therefore imply that
\[
p\in\mathbb P(\ker(\ell_i^\top))=\lambda_i.
\]
Thus at least three image lines pass through $p$, contradicting $\boldsymbol\ell\in U$. Hence the rank-one case cannot occur on $U$.
This proves that
\[
V(I)\cap U\subseteq \widehat{R}_{\bar{\mathbf{L}}}.
\]
By the density of \(V(I)\cap U\) in \(V(I)\), we obtain
\[
V(I)\subseteq \widehat{R}_{\bar{\mathbf{L}}}.
\]
Combining the two inclusions gives
\[
V(I)=\widehat{R}_{\bar{\mathbf{L}}}.
\]

Finally, we show that \(X_{\bar{\mathbf{L}}}\) is Zariski dense in \(\widehat{R}_{\bar{\mathbf{L}}}\) directly from the definition of the affine cone. Let
\[
\pi:(\mathbb C^3\setminus\{0\})^n\longrightarrow (\mathbb P^2)^n
\]
be the quotient map. The affine cone over \(R_{\overline{\mathbf L}}\) is the Zariski closure in \((\mathbb C^3)^n\) of \(\pi^{-1}(R_{\overline{\mathbf L}})\). Moreover,
\[
\pi^{-1}(R_{\overline{\mathbf L}}) = \{\boldsymbol\ell\in \widehat{R}_{\overline{\mathbf L}}\mid \ell_i\neq 0 \text{ for all }i\} =X_{\overline{\mathbf L}}.
\]
Therefore
\[
\overline{X_{\overline{\mathbf L}}}=\widehat{R}_{\overline{\mathbf L}},
\]
so \(X_{\overline{\mathbf L}}\) is dense by definition of the affine cone.
\end{proof}

\begin{figure}
    \centering
    \parbox{1.8in}{\fbox{%
\hspace{-0.37cm}
\definecolor{dtsfsf}{rgb}{0.8274509803921568,0.1843137254901961,0.1843137254901961}
\definecolor{qqzzqq}{rgb}{0,0.6,0}
\begin{tikzpicture}[scale=0.3, line cap=round,line join=round,>=triangle 45,x=1cm,y=1cm]
\clip(-7.4,-3.6) rectangle (6.7,10.5);
\draw [line width=0.8pt,color=qqzzqq,domain=-7.4:6.7] plot(\x,{(-10.262326388888898-3.6197916666666683*\x)/-0.1333333333333302});
\draw [line width=0.8pt,color=qqzzqq,domain=-7.4:6.7] plot(\x,{(-26.7+1*\x)/-10});
\draw [line width=0.8pt,color=qqzzqq,domain=-7.4:6.7] plot(\x,{(-19.8-3*\x)/-4});
\draw [line width=0.8pt,color=dtsfsf,domain=-7.4:6.7] plot(\x,{(-8.915972222222225-6.302083333333333*\x)/5.32});
\begin{scriptsize}
\draw [fill=qqzzqq] (-2.7266666666666697,2.942708333333347) circle (5pt);
\draw[color=qqzzqq] (-1,2) node {im$(C)$};
\draw[color=qqzzqq] (-1.5,8.7) node {$\ell_2$};
\draw[color=qqzzqq] (1,7.3) node {$\ell_3$};
\draw[color=qqzzqq] (5.2,3) node {$\ell_n$};
\draw[color=dtsfsf] (-6,6.8) node {$\ell_1$};
\end{scriptsize}
\end{tikzpicture}}}
    \quad
    \parbox{1.8in}{\fbox{%
\hspace{-0.25cm}
\definecolor{qqzzqq}{rgb}{0,0.6,0}
\begin{tikzpicture}[scale=0.3, line cap=round,line join=round,>=triangle 45,x=1cm,y=1cm]
\clip(-7.5,-4.7) rectangle (6.6,9.4);
\draw [line width=0.8pt,domain=-3.83:-3.74] plot(\x,{(-35.714583333333366-9.479166666666668*\x)/0.05333333333332968});
\draw [line width=0.8pt,color=qqzzqq,domain=-7.5:9] plot(\x,{(6.7246527777778535-5*\x)/5.533333333333337});
\draw [line width=0.8pt,color=qqzzqq,domain=-7.5:9] plot(\x,{(-2.257291666666614+0.6770833333333333*\x)/4.693333333333337});
\begin{scriptsize}
\draw (-1.3,8.5) node {$\ell_{k+1},\ldots\ell_n$};
\draw[color=qqzzqq] (1.2,2) node {$\ell_{1}$};
\draw[color=qqzzqq] (-6.5,-0.6) node {$\ell_2$};
\draw [fill=qqzzqq] (-3.793818078584801,4.643447560970213) circle (5pt);
\draw [fill=qqzzqq] (-3.761932746896254,-1.0236719383617077) circle (5pt);
\end{scriptsize}
\end{tikzpicture}}}
    \quad
    \parbox{1.8in}{\fbox{%
\begin{tikzpicture}[scale=0.3, line cap=round,line join=round,>=triangle 45,x=1cm,y=1cm]
\clip(-7.4,-4.6) rectangle (6.7,9.5);
\draw [line width=0.8pt,domain=-7.40666666666667:8.873333333333331] plot(\x,{(-11.1148-6.38*\x)/4.8});
\draw [line width=0.8pt,domain=-7.40666666666667:8.873333333333331] plot(\x,{(-54.2206-4.54*\x)/-10.18});
\draw [line width=0.8pt,domain=-7.40666666666667:8.873333333333331] plot(\x,{(-11.46-7.62*\x)/0.2});
\begin{scriptsize}
\draw (-5,6.1) node {$\ell_1$};
\draw (-6.2,1.6) node {$\ell_2$};
\draw (-0.5,7.356770833333345) node {$\ell_n$};
\end{scriptsize}
\end{tikzpicture}}}
    \caption{
Image configurations allowed by the incidence
equations for cameras of different ranks.
Left: For a rank-one camera, image lines
corresponding to world lines not contained in
the kernel plane pass through the image point.
A world line contained in the kernel plane
imposes no restriction on its image line.
Middle: For a rank-two camera, world lines
disjoint from the kernel line project to the
same image line. A world line meeting, but not
equal to, the kernel line collapses to a point,
and its assigned image line need only pass
through that point. A world line equal to the
kernel line imposes no restriction.
Right: An admissible rank-three camera determines
each image line uniquely.
}\label{fig:degreesOfFreedom}
\end{figure}
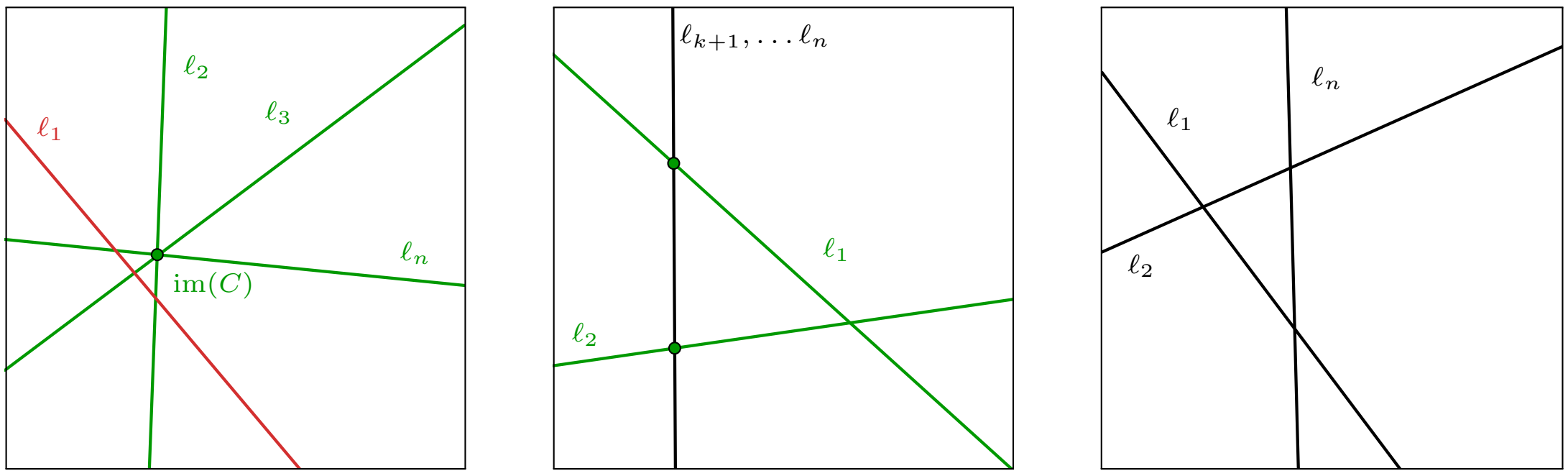

\begin{remark}
Theorem~\ref{thm:vanishing-ideal} concerns the
saturated ideal $I$, not the unsaturated ideal $J$.
The rank-one example preceding
Definition~\ref{def:generalPosition} shows that
$V(J)$ may contain loci of dimension larger than
the resectioning variety.
\Cref{fig:degreesOfFreedom} illustrates the image configurations allowed by cameras of different ranks.
\end{remark}

\begin{remark}
Without the no-$(n-1)$-secant hypothesis, rank-two
cameras require a separate smoothing argument.
For such a camera $C$, put
\[
W:=\ker \widetilde C,\qquad L':=\ker C,\qquad
H_i:=\ker(\ell_i^\top),\qquad
\lambda_i:=\mathbb P(H_i).
\]
If $L_i\cap L'=\{p_i\}$ and $L_i\ne L'$, choose
a nonzero vector $\widetilde p_i\in W$ representing
$p_i$, and a vector $r_i$ with
$[r_i]\in L_i\setminus L'$.

A linear map $T:W\to\mathbb C^3$ used in a
first-order smoothing construction must satisfy
the incidence conditions
\[
T(\widetilde p_i)\in H_i
\quad\text{when }L_i\cap L'=\{p_i\},
\qquad
T(W)\subseteq H_i
\quad\text{when }L_i=L'.
\]
For the nondegenerate first-order construction, we additionally impose that $T(\widetilde p_i)$ and $Cr_i$ are linearly independent in the first case, and that $\operatorname{rank}T=2$ in the second. These conditions are not asserted to be necessary for arbitrary smoothings.

The incidence conditions give
\[
\rho(L')
:=
\#\{i\mid L_i\cap L'\ne\varnothing,\ L_i\ne L'\}
+
2\#\{i\mid L_i=L'\}
\]
homogeneous linear equations on the six-dimensional space $\operatorname{Hom}(W,\mathbb C^3)$. These equations need not be independent. Thus $\rho(L')\leq5$ guarantees a nonzero solution to the incidence equations, but does not guarantee the additional independence and rank conditions. To use this approach for a statement about $J$, one would still need to establish the smoothing conditions on a dense open subset of each rank-two component and then invoke closedness of the resectioning cone.
\end{remark}
\vspace{0.4cm}

It remains to prove that \(I\) is radical. Together with
\(V(I)=\widehat{R}_{\overline{\mathbf L}}\), this will identify \(I\) with the full vanishing ideal
of the affine cone. The final step will then pass from the affine cone to the multiprojective variety using the dense nonzero-coordinate cone \(X_{\overline{\mathbf L}}\subset \widehat R_{\overline{\mathbf L}}\).

Before proving radicality, we record the dimension and irreducibility of the affine cone. This supplies the expected codimension \(2n-11\), which is used both in the local Eagon--Northcott argument and in the Jacobian computation.

\begin{lemma}\label{lem:resectioning-cone-irreducible}
If the line configuration \(\overline{\mathbf{L}}\) is in general position, then $\widehat{R}_{\bar{\mathbf{L}}}$ is irreducible and of dimension $11+n$.
\end{lemma}
\begin{proof}
We use the open set \(\Omega_{\overline{\mathbf L}}\) and the map \(\gamma_{\overline{\mathbf L}}\) from the definition of the resectioning variety:
\[
\gamma_{\overline{\mathbf L}}:\Omega_{\overline{\mathbf L}}\longrightarrow (\PP^2)^n,\qquad C\longmapsto (CL_1,\ldots,CL_n).
\]
By definition, \(R_{\overline{\mathbf L}}\) is the closure of the image of \(\gamma_{\overline{\mathbf L}}\). Since \(\Omega_{\overline{\mathbf L}}\) is irreducible, \(R_{\overline{\mathbf L}}\) is irreducible and
\[
\dim R_{\overline{\mathbf L}}\leq \dim \PP(\CC^{3\times 4})=11.
\]

We now prove the reverse inequality. By the generic-rank hypothesis, there is a nonempty open subset $\Omega'\subseteq\Omega_{\overline L}$ such that, for every $C\in\Omega'$, the image tuple
\[
\ell:=\gamma_{\overline L}(C)
\]
has an incidence matrix of rank eleven.
Choose an affine representative \(\widetilde C\)
of the projective camera \(C\). The incidence equations give
\[
M(\boldsymbol\ell)\operatorname{vec}(\widetilde C)=0.
\]
Since \(M(\boldsymbol\ell)\) has twelve columns and rank eleven,
\[
\ker M(\boldsymbol\ell) = \mathbb C\,\operatorname{vec}(\widetilde C).
\]

Thus, if another projective camera \(C'\in\Omega_{\bar{\mathbf L}}\) satisfies \(\gamma_{\bar{\mathbf L}}(C')=\ell\), any affine representative \(\widetilde C'\) also satisfies
\[
M(\boldsymbol\ell)\operatorname{vec}(\widetilde C')=0,
\]
so \(C'\sim C.\)
\par
Thus \(\gamma_{\overline{\mathbf L}}\) has a finite fiber at \(C\), so the general fiber of \(\gamma_{\overline{\mathbf L}}\) is finite. It follows from the fiber dimension theorem that
\[
\dim R_{\overline{\mathbf L}}=\dim\Omega_{\overline{\mathbf L}}=11.
\]

Finally, the projection \(X_{\overline{\mathbf L}}\to R_{\overline{\mathbf L}}\) is a Zariski locally trivial \((\mathbb C^*)^n\)-bundle. On a product of standard projective coordinate charts, normalize one nonzero coordinate in each image-line block and record its nonzero scale. Since the base is irreducible of dimension \(11\), the total space is irreducible of dimension \(11+n\). Its closure is \(\widehat R_{\overline{\mathbf L}}\), which is therefore irreducible and has the same dimension. The projection is used only on \(X_{\overline{\mathbf L}}\), where all image-line blocks are nonzero.
\end{proof}

We now turn to radicality. A Jacobian rank computation at one smooth point shows only generic reducedness; to conclude that \(I\) is radical, we first rule out embedded associated primes. This is where the saturation is used algebraically. It ensures that every associated prime of \(R/I\) meets
the open set
\[
U=\operatorname{Spec}(R)\setminus V(K).
\]
On this open set \(I\) and \(J\) agree, so the determinantal structure of \(J\) can be used locally without requiring \(J\) to be Cohen--Macaulay on all of \(\operatorname{Spec}(R)\).

\begin{lemma}\label{lem:I-unmixed}
If the line configuration \(\overline{\mathbf L}\) is in general position, then the ideal \(I=J:K^\infty\) is unmixed of codimension \(2n-11\).
\end{lemma}

\begin{proof}
Let
\[
U:=\operatorname{Spec}(R)\setminus V(K).
\]
By \Cref{lem:saturation-properties}, no associated prime of \(R/I\) contains \(K\), and \(I_g=J_g\) for every \(g\in K\). Since these principal opens cover \(U\), we have \(I\mathcal O_U=J\mathcal O_U\).

By \Cref{lem:saturated-zero-set}, \(V(I)=\widehat{R}_{\overline{\mathbf L}}\), and by \Cref{lem:resectioning-cone-irreducible} this variety is irreducible of dimension \(n+11\). Hence, on every nonempty open \(D(g)\cap V(I)\) with \(g\in K\), the common
zero set \(V(I_g)=V(J_g)\) has codimension
\[
3n-(n+11)=2n-11.
\]
Equivalently, whenever \(J_g\neq R_g\), every minimal prime of \(J_g\) has height \(2n-11\) since $V(I)$ is irreducible. This is exactly the expected height for the ideal of maximal minors of the \(2n\times 12\) matrix \(M(\boldsymbol\ell)\). The regular ring \(R_g\) is Cohen--Macaulay, so \(\operatorname{grade}_{R_g}(J_g)=\operatorname{ht}(J_g)=2n-11\). This is the expected-grade hypothesis of the Eagon--Northcott theorem \cite[Theorem~A2.60]{Eisenbud2005Syzygies}, which gives a free resolution of \(R_g/J_g\) of length \(2n-11\).  For any prime $\mathfrak q\supseteq J_g$ of $R_g$,
localizing the resolution gives
$\operatorname{pd}_{(R_g)_{\mathfrak q}}
(R_g/J_g)_{\mathfrak q}\le 2n-11$.
The Auslander--Buchsbaum formula then gives
$$\operatorname{depth}(R_g/J_g)_{\mathfrak q}
\ge \dim (R_g)_{\mathfrak q}-(2n-11)
=\dim (R_g/J_g)_{\mathfrak q},$$
where the last equality uses the dimension formula
for localizations of polynomial rings and the fact
that every minimal prime of $J_g$ has height $2n-11$.
Since depth is at most dimension, equality holds.
Thus $R_g/J_g$ is Cohen--Macaulay. Equivalently, \(\mathcal O_U/J\mathcal O_U\) is Cohen--Macaulay.

Now let \(\mathfrak p\in\operatorname{Ass}(R/I)\). By \Cref{lem:saturation-properties}, choose \(g\in K\setminus\mathfrak p\). Localizing at \(g\), the prime \(\mathfrak p_g\) is an associated prime of
\[
(R/I)_g=(R/J)_g.
\]
Since \(R_g/J_g\) is Cohen--Macaulay, all of its associated primes are minimal and have codimension~\(2n-11\). Hence \(\mathfrak p\) is minimal over \(I\) and has codimension
\(2n-11\). Thus all associated primes of \(R/I\) are minimal of the same codimension, so \(I\) is unmixed of codimension \(2n-11\).
\end{proof}

The Cohen--Macaulay conclusion on \(U\) is stronger than needed for radicality: we use only the absence of embedded associated primes. For this consequence, it would suffice to apply the local resolution-length bound and the Auslander--Buchsbaum formula at the associated primes, all of which lie in \(U\). By \Cref{lem:I-unmixed}, \(I\) has no embedded associated primes. To prove radicality, it therefore remains to establish generic reducedness. The Jacobian computation below is used only for this purpose.
\begin{proposition}
If the line configuration \(\overline{\mathbf{L}}\) is in general position, then the ideal \(I\) is radical.
\end{proposition}

\begin{proof}
By \Cref{lem:saturated-zero-set}, we have
\[
V(I)=\widehat{R}_{\bar{\mathbf{L}}},
\]
and by \Cref{lem:resectioning-cone-irreducible} the affine cone \(\widehat{R}_{\bar{\mathbf{L}}}\) is irreducible of dimension \(n+11\). Since
\[
R=\CC[\ell_{i,j}\mid 1\le i\le n,\ 1\le j\le 3]
\]
has dimension \(3n\), it follows that
\[
\operatorname{codim} I = 3n-(n+11)=2n-11.
\]

By \Cref{lem:I-unmixed}, it is enough to show that \(R/I\) is generically reduced. We do this by finding a closed point at which the scheme \(\operatorname{Spec}(R/I)\) is smooth of codimension \(2n-11\). Smoothness of its reduced support alone would not suffice. Let \(U:=\operatorname{Spec}(R)\setminus V(K)\), as above.

Let \(m_1,\dots,m_N\) denote the maximal minors of \(M(\boldsymbol\ell)\), and let
\[
\mathrm{Jac}\,(\boldsymbol\ell) = \left( \frac{\partial m_a}{\partial \ell_{i,j}} \right)
\]
be the Jacobian matrix of these generators. We will show that there exists a point \(\boldsymbol\ell\in V(I)\cap U\) at which
\[
\mathrm{rank}\, \mathrm{Jac}\,(\boldsymbol\ell)=2n-11.
\]
Since \(I\) and \(J\) agree locally on \(U\), the Jacobian criterion then proves that \(\operatorname{Spec}(R/I)\) is smooth at \(\boldsymbol\ell\). Its smooth locus is open and, because its support is irreducible, contains the generic point.

Choose an admissible projective camera $[C]$ whose image lines have no triple concurrence and whose
incidence matrix has rank eleven. Such a camera exists because these conditions define nonempty open subsets, by the proof of
\Cref{lem:cone-contained-in-saturation} and by condition 4 of
\Cref{def:generalPosition}, of the irreducible admissible camera space $\Omega_{\overline L}$. Fix a nonzero matrix representative $C$. For each $i$, choose a nonzero normal vector $\ell_i\in\mathbb C^3$ representing the projective image line $C(L_i)$, and set
\[
\ell:=(\ell_1,\ldots,\ell_n).
\]
Then $\boldsymbol\ell\in\widehat R_{\overline L}\cap U$. Rescaling the normal vectors only rescales the corresponding row blocks of~$M(\boldsymbol\ell)$, so $\operatorname{rank}M(\boldsymbol\ell)=11$. Its kernel is therefore spanned by $\operatorname{vec}(C)$. Since \(\boldsymbol\ell\in U\), the saturated ideal \(I\) and the maximal-minor ideal \(J\) agree in a neighborhood of \(\boldsymbol\ell\). Thus the Jacobian of the maximal minors of \(M(\boldsymbol\ell)\) is a valid local Jacobian test for \(I\) at this point. Let \(A=M(\boldsymbol\ell)\). Consider the factorization
\[
\mathrm{Jac}\,(\boldsymbol\ell)=J_1J_2,
\]
where \(J_1\) is the differential of the map sending a \(2n\times 12\) matrix to its maximal minors, evaluated at \(A\), and \(J_2\) is the differential of the map \(\boldsymbol\ell\mapsto M(\boldsymbol\ell)\).

Let \(W=\mathbb C^{2n}\), \(V=\mathbb C^{12}\), and let \(c=\operatorname{vec}(C)\). Since \(A\) has rank \(11\) and \(\ker A=\mathbb C c\), the determinantal variety
\[
D:=\{B\in \operatorname{Hom}(V,W)\mid \operatorname{rank} B\leq 11\}
\]
is smooth at \(A\), and its tangent space is
\[
T_A D=\{\dot A\in \operatorname{Hom}(V,W)\mid \dot A(c)\in \operatorname{im}(A)\}.
\]

The ideal of maximal minors of a generic $2n\times 12$ matrix is prime
\cite[Theorem~2.10]{BrunsVetter} (see also \cite[Theorem~18.18]{Eisenbud1995}), so the
minors define $D$ with its reduced structure, and $J_1$ has kernel~$T_AD$ and rank
$\operatorname{codim}_A D=2n-11$.

Equivalently, the normal quotient is measured by the map
\[
\operatorname{Hom}(V,W)\longrightarrow W/\operatorname{im}(A), \qquad \dot A\longmapsto [\dot A(c)].
\]
This quotient has dimension
\[
(2n-11)(12-11)=2n-11,
\]
so it is enough to show that the composition
\[
\mathbb C^{3n} \xrightarrow{\;dM_{\boldsymbol\ell}\;} \operatorname{Hom}(V,W) \longrightarrow W/\operatorname{im}(A)
\]
is surjective.

For a tangent vector \(\delta\boldsymbol\ell=(v_1,\ldots,v_n)\), with \(v_i\in \mathbb C^3\), we have
\[
dM_{\boldsymbol\ell}(\delta\boldsymbol\ell)(c) = 
\bigl(
v_1^\top C X_1,\,
v_1^\top C Y_1,\,
\ldots,\,
v_n^\top C X_n,\,
v_n^\top C Y_n
\bigr)^\top
\in W.
\]
Because the center of \(C\) does not lie on \(L_i\), the restriction of \(C\) to \(L_i\) does not collapse \(L_i\). Hence the two image points \(C X_i\) and \(C Y_i\) are linearly independent in \(\mathbb C^3\). Therefore, the linear map
\[
\mathbb C^3\longrightarrow \mathbb C^2, \qquad
v_i\longmapsto \bigl(v_i^\top C X_i,\ v_i^\top C Y_i\bigr)
\]
is surjective for every \(i\). Since the \(v_i\)'s vary independently, the vector
\[
dM_{\boldsymbol\ell}(\delta\boldsymbol\ell)(c)
\]
ranges over all of \(W=\mathbb C^{2n}\). Its image in \(W/\operatorname{im}(A)\) is therefore also surjective.

Thus \(\operatorname{Im}(J_2)\) meets \(T_A D=\ker(J_1)\) transversally, and
\[
\operatorname{rank}\mathrm{Jac}(\boldsymbol\ell)=\operatorname{codim}_A(D)=2n-11.
\]
The Jacobian criterion therefore gives generic
reducedness of $B:=R/I$. By \Cref{lem:I-unmixed}, all associated primes of $B$ are minimal. Suppose that the nilradical $N$ of $B$ is nonzero. Since $B$ is Noetherian, $N$ has an associated
prime
\[
\mathfrak p\in\operatorname{Ass}_B(N) \subseteq\operatorname{Ass}_B(B).
\]
Thus $\mathfrak p$ is minimal. Generic reducedness implies that $B_{\mathfrak p}$ is reduced, so $N_{\mathfrak p}=0$. This contradicts~$\mathfrak p\in\operatorname{Ass}_B(N)$. Therefore $B$ is reduced, and $I$ is radical.
\end{proof}

We can now pass from the set-theoretic statement to the ideal-theoretic one.
\begin{corollary}
If the line configuration \(\overline{\mathbf{L}}\) is in general position, then
\[
I = I(\widehat{R}_{\bar{\mathbf{L}}}).
\]
\end{corollary}

\begin{proof}
By \Cref{lem:saturated-zero-set}, \(V(I)=\widehat{R}_{\bar{\mathbf{L}}}\). By the previous proposition, \(I\) is radical. Hence
\[
I = I(V(I)) = I(\widehat{R}_{\bar{\mathbf{L}}}).
\]
\end{proof}

\begin{corollary}
If the line configuration \(\overline{\mathbf{L}}\) is in general position, then \(I\) is prime.
\end{corollary}

\begin{proof}
Since \(\widehat{R}_{\bar{\mathbf{L}}}\) is irreducible, its vanishing ideal is prime. The result now follows from the previous corollary.
\end{proof}

It remains to translate the affine-cone statement into the multiprojective statement.
\begin{proof}[Proof of \Cref{thm:vanishing-ideal}]
We have shown that
\[
I=I(\widehat{R}_{\overline{\mathbf L}}).
\]
It remains only to pass from the affine cone to the multiprojective variety. Let
\[
B_i:=\langle \ell_{i,1},\ell_{i,2},\ell_{i,3}\rangle,
\qquad
B:=B_1\cap\cdots\cap B_n
\]
be the multigraded irrelevant ideal. Since \(I\) is multihomogeneous, the multiprojective vanishing ideal is interpreted in the Cox coordinate ring \(R\). Let
\[
\pi:(\mathbb C^3\setminus\{0\})^n\longrightarrow(\mathbb P^2)^n
\]
be the quotient map. By definition of the multiprojective vanishing ideal,
\[
I(R_{\overline{\mathbf L}})=I(\pi^{-1}(R_{\overline{\mathbf L}})).
\]
But
\[
\pi^{-1}(R_{\overline{\mathbf L}})
=X_{\overline{\mathbf L}}
=\widehat{R}_{\overline{\mathbf L}}\setminus V(B),
\]
and \Cref{lem:saturated-zero-set} shows that \(X_{\overline{\mathbf L}}\) is Zariski dense in
\(\widehat{R}_{\overline{\mathbf L}}\). Therefore
\[
I(R_{\overline{\mathbf L}})
=I(X_{\overline{\mathbf L}})
=I(\widehat{R}_{\overline{\mathbf L}})
=I.
\]
Equivalently, the irrelevant saturation step gives
\[
I(\widehat{R}_{\overline{\mathbf L}}):B^\infty=I(\widehat{R}_{\overline{\mathbf L}})
\]
because the removed irrelevant locus has dense complement in the affine cone. This proves the theorem.
\end{proof}

\section{Euclidean distance degree}\label{sec:edd}

\Cref{thm:vanishing-ideal} answers the question of exact data. In practice, the observed
image lines are noisy, and one seeks the point of $R_{\overline{\mathbf L}}$ closest to the observation. The algebraic complexity of this optimization problem is measured by
the Euclidean distance degree \cite{Draisma2016EDDegree,breiding2024metric}: the number of complex critical
points of the squared distance from a generic data point to the variety.

There is no canonical Euclidean structure on $(\PP^2)^n$, so a distance degree depends on
a choice of chart and metric. We use the affine chart in which each image line is
normalized as~$\ell_i=(z_{i,1},z_{i,2},1)$, that is, the chart of lines not passing
through the point $(0:0:1)$, and the standard squared Euclidean distance
$d_u(z)=\sum_{i=1}^n\sum_{k=1}^2 (z_{i,k}-u_{i,k})^2$ on the coordinates~$z\in\CC^{2n}$. Let~$\mathcal X_{\overline{\mathbf L},n}\subset\CC^{2n}$ denote the
affine variety $R_{\overline{\mathbf L}}$ in this chart; by \Cref{thm:vanishing-ideal}
its ideal is obtained from $I$ by setting $\ell_{i,3}=1$, and for $n=6$ it is generated
by the single polynomial $\det M(\boldsymbol\ell)|_{\ell_{i,3}=1}$. The numbers below are therefore
not comparable with distance degrees computed for other charts or metrics, such as the
angular distance used for line multiview varieties\cite{breiding2023line}.

We parametrize $\mathcal X_{\overline{\mathbf L},n}$ by cameras. Writing the camera
matrix as $A\in\CC^{3\times 4}$ with $A_{34}=1$, which fixes the scale, the image line of
$L_i$ is $\ell_i(A)=(AX_i)\times(AY_i)$ and $z_i(A)$ is its normalization. The critical
points of $d_u\circ z$ are the solutions of the $11$ equations
$\partial\,d_u(z(A))/\partial A_{jk}=0$ in the $11$ unknowns $A_{jk}$, with parameters
$(u,X,Y)\in\CC^{10n}$. We solved this system by monodromy in HomotopyContinuation.jl
\cite{HomotopyContinuationJL}, starting from a random camera and its exact image, and
stopped when no new solutions appeared over several consecutive loops.

The count obtained in the camera chart equals the Euclidean distance degree of
$\mathcal X_{\overline{\mathbf L},n}$. Indeed, by the generic-rank condition in
\Cref{def:generalPosition} the map $A\mapsto z(A)$ is injective and immersive on a dense
open subset of admissible cameras, and for generic $u$ the critical points of $d_u$ on
$\mathcal X_{\overline{\mathbf L},n}$ avoid any fixed proper closed subset, in particular
the chart boundary $\ell_{i,3}=0$, the images of rank-deficient cameras and the locus
$A_{34}=0$. Hence for generic $u$ the critical points in the camera chart are in
bijection with the critical points on $\mathcal X_{\overline{\mathbf L},n}$.

\begin{table}[ht]\centering
\begin{tabular}{c|ccccc}
$n$ & 6 & 7 & 8 & 9 & 10\\\hline
$\operatorname{EDD}(\mathcal X_{\overline{\mathbf L},n})$ & 3692 & 24590 & 83375 & 208007 & 433992
\end{tabular}
\caption{Numbers of critical points found by monodromy for random lines in general
position and random data~$u$.}
\label{tab:edd}
\end{table}

\begin{conjecture}\label{conj:edd}
For $n\geq 6$ and general $\overline{\mathbf L}\in\Gr(1,\PP^3)^n$, the Euclidean
distance degree of $\mathcal X_{\overline{\mathbf L},n}$ with respect to the normalized
image-line chart is
\[
\operatorname{EDD}(\mathcal X_{\overline{\mathbf L},n})
=\tfrac{1}{12}\bigl(3773n^4-57270n^3+316957n^2-765540n+707604\bigr).
\]
\end{conjecture}

The quartic is the unique polynomial of degree at most four through the five values of
\Cref{tab:edd}; the values are not consistent with any cubic. The predictions for $n=11$
and $n=12$ are $804382$ and $1369775$. An unfinished enumeration at $n=11$ has found
$804253$ candidates. We stress that the counts in \Cref{tab:edd} are lower bounds
produced by a heuristic stopping rule and have not been certified.
For comparison, the conjectured Euclidean distance degree of the point resectioning
variety is a cubic in the number of points \cite[Conjecture~23]{Connelly23}; the ratio of
the counts above to that cubic grows roughly linearly in $n$ (approximately
$54,68,80,92,104$ for $n=6,\dots,10$), consistent with one extra degree in $n$.

\section{Outlook}\label{sec:outlook}

\paragraph{Duality.} The universal incidence correspondence of \Cref{sec:setup} contains
both the line multiview variety and the line resectioning variety as fibers of its two
projections:
\[
\begin{tikzcd}[column sep=small]
& \Gamma^{m,n}_{\mathcal C,\mathbf L,\boldsymbol\ell}\subseteq(\PP^{11})^m\times\Gr(1,\PP^3)^n\times(\PP^2)^{mn}
\arrow[dl,"\text{fix }\bar{\mathcal C}"'] \arrow[dr,"\text{fix }\overline{\mathbf L}"] & \\
\Gamma^{m,n}_{\bar{\mathcal C},\boldsymbol\ell}\ \text{(line multiview)} & &
\Gamma^{m,n}_{\overline{\mathbf L},\boldsymbol\ell}\ \text{(line resectioning)}
\end{tikzcd}
\]
For cameras and lines in general position, one can study if there is a single description of the
vanishing ideal of $\Gamma^{m,n}_{\mathcal C,\mathbf L,\boldsymbol\ell}$ from which both
\cite[Theorem 1.1]{breiding2023line} and \Cref{thm:vanishing-ideal} follow by
specialization. Furthermore, one could investigate a framework for further study of the duality, In particular, let~\(\Gamma^{m,n}_{\mathcal C,\mathbf q,\mathbf p}\) be the universal incidence correspondence for points. Does there exist rational morphisms
\[\phi_x:\Gamma^{m,n}_{\bar{\mathcal C},\mathbf x}\dashrightarrow\Gamma^{m,n}_{\bar{\mathbf q},\mathbf x}\quad\quad \psi_x:\Gamma^{m,n}_{\bar{\mathbf q},\mathbf x}\dashrightarrow\Gamma^{m,n}_{\bar{\mathcal C},\mathbf x}\]
\begin{center}and\end{center}
\[\phi_\ell:\Gamma^{m,n}_{\bar{\mathcal C},\boldsymbol\ell}\dashrightarrow\Gamma^{m,n}_{\bar{\mathbf L},\mathbf x}\quad\quad \psi_\ell:\Gamma^{m,n}_{\bar{\mathbf L},\mathbf x}\dashrightarrow\Gamma^{m,n}_{\bar{\mathcal C},\boldsymbol\ell}\]
which preserve algebraic structures?

\paragraph{Mixed problems.} In practice, point and line correspondences are
used together in image reconstruction
\cite{DuffPLMP}, camera pose estimation and
visual localization
\cite{Vakhitov2016PointsLines,Liu_2023_LIMAP}. The point resectioning ideal of \cite{Connelly23} is likewise generated by
maximal minors of a matrix that is linear in the image data, so a mixed configuration of
points and lines gives a stacked matrix of the same shape. The difficulty is in the
saturation: the degenerate loci for points and for lines are different, and the correct ideal to saturate by must account for both at once. We leave this to future work.

\paragraph{Families and metric geometry.}
Following the approach of Duff and Rydell
\cite{DuffRydell2024Metric}, one could investigate
families of line resectioning varieties, their
geometry, and their EDDs, and develop an analogous
notion of ED-equivalence.
In particular, it would be interesting to study
how prescribed incidence relations among the world
lines affect these properties.

\paragraph{Solvers.} \Cref{thm:vanishing-ideal} answers the algebraic question of which
image-line configurations are compatible with a single pinhole camera. The computational
question is answered by the same matrix. For $n\geq 6$ lines in general position and
exact data, the generic-rank condition says that $\ker M(\boldsymbol\ell)$ is spanned by
$\operatorname{vec}(C)$, so the camera is recovered by linear algebra; this is the line
analogue of the direct linear transform for points. For noisy data one seeks the point of
$R_{\overline{\mathbf L}}$ closest to the observed configuration, whose algebraic
complexity is the subject of \Cref{sec:edd}.

\medskip
\bibliographystyle{amsplain}
\bibliography{library.bib}
\end{document}